\documentclass[11pt,a4paper,reqno]{amsart}
\usepackage{amssymb,amsmath}
\usepackage{tikz,pgfplots}
\numberwithin{equation}{section}
\newcommand{\R}{\mathbb{R}}
\newcommand{\D}{\mathbb{D}}

\newcommand{\ii}{\infty}
\newcommand{\re}{\operatorname{Re}}
\newcommand{\im}{\operatorname{Im}}
\newcommand{\al}{\alpha}
\newcommand{\om}{\Omega}

\newcommand{\eps}{\varepsilon}
\newcommand{\pa}{\partial}

\newcommand{\dd}{\,\mathrm d}
\newcommand{\RR}{\widetilde{R}}

\newcommand{\ov}[1]{\overline{#1}}

\renewcommand{\proof}{\noindent{\bf Proof.}}

\renewcommand{\dfrac}{\displaystyle\frac}

\newcommand{\graf}[1]{\left\{\begin{array}{ll}#1\end{array}\right.}

\newtheorem{theorem}{Theorem}[section]
\newtheorem{proposition}[theorem]{Proposition}
\newtheorem{lemma}[theorem]{Lemma}
\newtheorem{corollary}[theorem]{Corollary}
\newtheorem{remark}[theorem]{Remark}
\newtheorem{definition}[theorem]{Definition}
\newcommand{\finedim}{\hspace{\fill}$\square$}

\newcommand{\brm}{\begin{remark}\rm}
\newcommand{\erm}{\end{remark}}
\newcommand{\bdf}{\begin{definition}\rm}
\newcommand{\edf}{\end{definition}}
\newcommand{\bte}{\begin{theorem}}
\newcommand{\ete}{\end{theorem}}
\newcommand{\bpr}{\begin{proposition}}
\newcommand{\epr}{\end{proposition}}
\newcommand{\ble}{\begin{lemma}}
\newcommand{\ele}{\end{lemma}}
\newcommand{\bco}{\begin{corollary}}
\newcommand{\eco}{\end{corollary}}
\newcommand{\beq}{\begin{equation}}
\newcommand{\eeq}{\end{equation}}
\newcommand{\bdm}{\begin{displaymath}}
\newcommand{\edm}{\end{displaymath}}

\begin{document}
\parindent=0pt

\title[Kirchhoff-Routh]{On the critical set of the Kirchhoff-Routh function}

\author[D. Bartolucci]{Daniele Bartolucci}
\address{Daniele Bartolucci, Department of Mathematics, University of Rome \emph{"Tor Vergata"}, Via della ricerca scientifica n.1, 00133 Roma.}
\email{bartoluc@mat.uniroma2.it}

\author[P.D. Thizy]{Pierre-Damien Thizy}
\address{Pierre-Damien Thizy, Institut Camille Jordan, Universit\'e Claude Bernard Lyon~1, B\^atiment Braconnier, 21 avenue Claude Bernard, 69622 Villeurbanne Cedex, France}
\email{pierre-damien.thizy@univ-lyon1.fr}

\thanks{ D.B.
is partially supported by the MIUR Excellence Department Project MatMod@TOV
awarded to the Department of Mathematics, University of Rome ``Tor Vergata'' and by PRIN project 2022, ERC PE1\_11,
``{\em Variational and Analytical aspects of Geometric PDEs}'', by the E.P.G.P. Project sponsored by the University of
Rome ``Tor Vergata'' and by INdAM-GNAMPA Project, CUP E53C25002010001.}

\thanks{{\bf Disclosure on AI assistance.} The authors used ChatGPT 6.0 Astra
for brainstorming, literature searches, manuscript editing and to work the numerical part.
In particular AI suggested the relevance of references \cite{CHe,RS,VW} which was not known to the authors. 
All the proof strategies and mathematical arguments were developed by the authors, who take full responsibility for the entire content of
the paper.
}

\begin{abstract}
We prove non existence of critical points of the Kirchhoff-Routh $N$-function for $N\geq 2$ for a large class of domains, generalizing known results
in two directions. On one side we show that non existence of critical points holds true not only for convex domains but in fact for a much larger class which,
surprisingly enough, includes also non star-shaped, dumbell type domains. On the other side we prove the result essentially
with no regularity assumptions about the domain. We obtain this level of generality because the proof
is based on Riemann maps theory, showing that the derivative of the Kirchhoff-Routh $N$-function, along suitably defined curves,
must be strictly positive.
\end{abstract}
\maketitle

\section{Introduction}\label{intro}
In this work, unless otherwise stated, $\om$ will always denote a simply connected and bounded domain and $G$ the corresponding Green's function,
to be defined as follows. Let $\D\subset \mathbb{C}$ denote the disk of unit radius and $g:\Omega\to\D$ be any conformal bijection.
For $\eta$ fixed in $\om$, put
\begin{equation}\label{eq:Green}
 G(z,\eta)=\frac1{2\pi}\log\left|\frac{1-g(z)\overline{g(\eta)}}{g(z)-g(\eta)}\right|, \quad z\ne \eta.
\end{equation}
The existence of $g$ is granted by the Riemann mapping theorem, while
it can be shown (see the Appendix \S \ref{app:1}) that $G(z,\eta)$ coincides with the unique solution of the standard PDE with Dirac datum and suitable
boundary conditions of Dirichlet type. Let
$$
-H(z,\eta)=G(z,\eta)+\frac{1}{2\pi}\log{|z-\eta|}, \quad z\neq \eta\in \om,
$$
and
$$
R(z)=\lim\limits_{\eta\to z}H(z,\eta), \quad z\in \om,
$$
denote the Robin function. We will use also the corresponding expressions with real coordinates, $x=(x_1,x_2)\in{\om}$, $y=(y_1,y_2)\in{\om}$,
$z=z(x)=x_1+i x_2$ and $\eta=\eta(y)=y_1+i y_2$, which we denote as follows,
$$
G_c(x,y)=G(z(x),\eta(y)),\qquad R_c(x)=R(z(x)).
$$
Formula \eqref{eq:Green} gives
\begin{equation}\label{eq:H-formula}
 H(z,\eta)=\frac1{2\pi}\log\left|
 \frac{g(z)-g(\eta)}{z-\eta}\right|
 -\frac1{2\pi}\log|1-g(z)\overline{g(\eta)}|.
\end{equation}
The quotient in the first term extends across $z=\eta$ with value $g'(\eta)$ and
it never vanishes, due to injectivity off the diagonal and
$g'\ne0$ on the diagonal. Consequently $H(z,\eta)$ extends
real-analytically across the diagonal in the interior. Therefore
\begin{equation}\label{eq:Robin-formula}
 R(z)=H(z,z)
 =-\frac1{2\pi}\log r_\Omega(z),\qquad
 r_\Omega(z):=\frac{1-|g(z)|^2}{|g'(z)|},
\end{equation}
where $r_\Omega$ is the conformal radius (\cite{B}). In particular, $R(z)$ is real analytic in $\om$.\\
Fix $N\geq 2$ and set
$$
\om_N=\{(z_1,\dots,z_N)\in (\om)^N: z_i \neq z_j,\;\forall\, i \neq j\},
$$
and
$$
\underline{m}=(m_1,\dots,m_N),\quad m_i>0,\, \forall\, i=1,\dots, N.
$$
Then, the Kirchhoff-Routh $N$-function (see \cite{Ki,Ro} and \cite{CCLin,CCLin2}) takes the form
\begin{align}\label{eq:KR}
H_N(z_1,\dots,z_N)=&H_{N,\om,\underline{m}}(z_1,\dots,z_N)\\
=&A\sum_{i=1}^{N}R(z_i)m_i^2-B\sum_{i \neq j}^{N}G(z_i,z_j)m_im_j,\;(z_1,\dots,z_N)\in \om_N, \nonumber
\end{align}
where $A>0,B>0$, whose more used values are $2A=1=2B$. We will often use the shorthand notation $H_N$.
For $N=1$, the Kirchhoff-Routh $1$-function is by definition just the Robin function $H_{1}(z)=H_{1,\om}(z)=R(z)$, $z\in\om$. It can be shown
that $R(z)\to +\ii$ as $z\to \pa \om$ (see the proof of Proposition \ref{pro:4.1}), whence $H_{1}$ admits at least one minimum point in $\om$. Let
$$
\Sigma_{N}=\Sigma_{N,\om}=\{ (\eta_1,\dots,\eta_N)\in\om_N\,|\,{D}H_{N}(\eta_1,\dots,\eta_N)=0\},
$$
be the set of critical points of $H_{N}$ in $\om_N$, i.e. $(\eta_1,\dots,\eta_N)\in\Sigma_{N}$
if and only if $$
 \dfrac{\pa H_{N}}{\pa z_j}(\eta_1,\dots,\eta_N)=0, \quad
 \dfrac{\pa H_{N}}{\pa \ov{z}_j}(\eta_1,\dots,\eta_N)=0, \quad \forall\,j=1,\dots,N.
 $$

Due to its fundamental role in the description of vortex dynamics (\cite{Ar,Ar2,Fl,MP,Ne}),
a lot of work has been done based on the structure of $\Sigma_{N}$, see
\cite{BP0,bart-5,BYZ,BBD0,BCN24,clmp1,CLW1,CLin2,CLin5,MMM,EGP,EMP1,EMP2,DDPM,WZ} and references quoted therein.
This motivated the increasing interest about fine properties
of $\Sigma_{N}$, a far from trivial problem in general even just in the particular case $N=1$,
see for example \cite{BH,BP1,BP2,CCL,CKLW,CLLW,GG,GGPY,Gr,G,linwang}.\\

We are concerned here with a result in \cite{Gr}, showing that, as far as $N\geq 2$ and $\om$ is smooth and convex, $\Sigma_{N}=\emptyset$, i.e., there are no
critical points of $H_{N}$. Our aim is to extend in two directions that result.
On one side we show that non existence of critical points holds true not only for convex domains but in fact for a larger class which,
surprisingly enough, includes also non star-shaped, dumbell type domains. On the other side, we prove the result essentially
with no regularity assumptions about $\om$. We obtain this level of generality because the proof is based just on Riemann maps theory.\\

{\bf Definition}[{\it The Robin$*$ class }]\\
{\it We say that an open set $\om$ belongs to the Robin$*$ class, $\om \in \mathfrak{R}*$, if $\om$ is bounded, simply connected and there exists
a Riemann map (i.e. a conformal bijection) $f:\D\to \om$ such that
\begin{equation}\label{eq:centered-estimate}
 {
 \re\!\left(\frac{f''(w)}{f'(w)}w\right)
 \leq\frac{2|w|^2}{1-|w|^2},\qquad w\in\D.
 }
\end{equation}}
Here and in the rest of this paper we denote
\begin{equation}\label{eq:robin-transform}
 \RR(w)=R(f(w))
 =-\frac{1}{2\pi}\log\bigl((1-|w|^2)|f'(w)|\bigr),\quad w\in\D.
\end{equation}
It is worth to remark that, in view of the classical formulas \eqref{eq:robin-transform} and \eqref{eq:RobD} below,
$\mathfrak{R}*$ is the set of those bounded and simply connected domains such that,
\begin{align*}
2\pi D \RR(w)[w]= \frac{2|w|^2}{1-|w|^2} - \re\!\left(\frac{f''(w)}{f'(w)}w\right)\geq 0,
\end{align*}
where, recalling that $\pa_{\overline{w}}\RR=\overline{\pa_w \RR}$, $D \RR(w)[w]$ denotes the real differential acting on
$(w,\overline{w})$, that is
\begin{align*}
D \RR(w)[w]= w \frac{\pa R(f(w))}{\pa{w}} + \overline{w} \frac{\pa R(f(w))}{\pa{\overline{w}}} = 2\re \left(w \frac{\pa \RR(w)}{\pa{w}}\right).
\end{align*}
In particular writing $w=re^{i\theta}$, this is the same as to say that
$$
\frac{d}{dr}\RR(re^{i\theta})=\frac1rD \RR(w)[w]\geq 0,
$$
which is the monotonicity of $R$ along the curves $r\mapsto f(r e^{i\theta})$.
Remark that on one side $\mathfrak{R}*$ contains the set of convex domains while on the other side,
even more interestingly than that, $\mathfrak{R}*$ contains domains of dumbbell type where the Robin function has
multiple critical points. However, the minimum of the Robin function
is always unique in $\mathfrak{R}*$ and any critical point other than the minimum
must be degenerate, see Proposition \ref{pro:4.1}. Therefore, the non existence of critical points of $H_{N}$ stated hereafter, is not
in contradiction with existence of critical points (of locally non vanishing degree) for $H_N$ with $N\geq2$ on dumbbell type domains
(\cite{MMM,EGP}). However, in the restricted class where the strict inequality in \eqref{eq:centered-estimate} is satisfied away from the origin,
then $R$ admits a unique critical point, see section \ref{app:3}. As wired as it may sound,
there are starshaped domains, whose Robin function admits a unique critical point, which are not in $\mathfrak{R}*$. See section \S \ref{app:3}
for examples and some properties of $\mathfrak{R}*$. However, this facts motivates the following definition.

{\bf Definition.}[{\it The Robin class }]\\
{\it We say that an open set $\om$ belongs to the Robin class, $\om \in \mathfrak{R}$, if it is bounded, simply connected and there exists
$p\in\om$ such that,
\begin{equation}\label{eq:classR}
(x-p)\cdot \nabla R_c(x)\geq 0 \quad \forall\,x\in \om.
\end{equation}
}

\medskip
\noindent
It can be shown by explicit examples that there are domains in $\mathfrak{R}$ which are not convex, although
if $\om\in \mathfrak{R}$ then it is star-shaped. However, even the class $\mathfrak{R}$ fails to include the full set of star-shaped domains,
see section \ref{app:2} for examples and some properties of $\mathfrak{R}$.

\begin{theorem}\label{thm:main}
Let $\om\in \mathfrak{R}$ or $\om\in \mathfrak{R}*$.
Then, for every $N\geq2$, every $A,B>0$, and every choice
$m_i>0$, we have $\Sigma_{N}=\emptyset$. In particular, if $\om\in \mathfrak{R}*$, and $z_i=f(w_i)=g^{-1}(w_i)$, $i=1,\cdots,N$,
\begin{equation}\label{eq:variation*}
\left.\frac{\mathrm d}{\mathrm dt}\right|_{t=0}
\!\!\! H_{N,\om,\underline{m}}\bigl(f(e^t w_1),\ldots,f(e^t w_N)\bigr)>0,\quad \forall (z_1,\dots,z_N)\in\om_N,
\end{equation}
while if $\om\in \mathfrak{R}$ we have,
\begin{equation}\label{eq:variation}
\left.\frac{\mathrm d}{\mathrm dt}\right|_{t=0}
\!\!\! H_{N,\om,\underline{m}}\bigl(p+e^t(z_1-p),\ldots,p+e^t(z_N-p)\bigr)>0,\quad \forall (z_1,\dots,z_N)\in\om_N.
\end{equation}
\end{theorem}

The result extends the non existence Theorem in \cite{Gr} in two directions, since the domains were assumed there to be smooth and convex.
On one side, as mentioned above, there are domains in $\mathfrak{R}$ which are not convex and in particular domains in $\mathfrak{R}*$ which
are not even star-shaped. However, as far as the domain is at least of class $C^{1,1}$, the argument in \cite{Gr} seem to work fine
for domains in the Robin class. On the other side, the interest of the result is that there is no need of any regularity assumption of any sort about $\om$.
This is due to the fact that, compared to \cite{Gr}, we adopt an entirely different argument,
based on Riemann maps theory. From this point of view the proof is much easier for domains in $\mathfrak{R}*$, because
the monotonicity of $r\to R(f(re^{i\theta}))$, after pull back on $\D_N$ via a suitable Riemann map, turns out to be a rather natural condition which
guarantees that \eqref{eq:variation*} holds true. In fact, the condition defining $\mathfrak{R}*$, i.e. \eqref{eq:centered-estimate},
enures that certain negative contribution is compensated by the variation of the Robin terms. The argument in $\mathfrak{R}$ is more tricky. The condition
\eqref{eq:classR} ensures that the variation of the terms due to the Robin part is nonnegative, but it has to be used
in a rather delicate way to prove also that the sign of each Green functions term is positive.\\

A final remark is due about the addition of positive logarithmic weights to $H_N$,
\[
 H^V_{N,\Omega,\underline{m}}(z_1,\dots,z_N)
 =A\sum_{i=1}^N m_i^2
 \left(R(z_i)-\frac{1}{4\pi}\log V(z_i)\right)
 -B\sum_{i\ne j}^NG(z_i,z_j)m_i m_j,
\]
where $V\in C^1(\Omega)$ is strictly positive. The conclusion of Theorem \ref{thm:main}
remains valid if $V$ is nonincreasing along the same variations used in its proof. More precisely, it suffices
that
\[
 \begin{cases}
 (x-p)\cdot\nabla V(x)\leq0 & x\in\Omega,
       \quad \Omega\in\mathfrak R,\\[2pt]
 D (V\circ f)(w)[w]\leq0 & w\in\mathbb D,
       \quad \Omega\in\mathfrak R^*.
 \end{cases}
\]
Indeed, the derivative of the additional term is
$-A(4\pi)^{-1}\sum_i m_i^2D\log V(z_i)[X(z_i)]\geq0$,
with $X(x)=x-p$ in the first case and $X(f(w))=wf'(w)$ in the second.
The interaction contribution is unchanged and remains strictly positive
for $N\geq2$. More generally, writing
$R_V=R-(4\pi)^{-1}\log V$, the separate sign condition on $V$ may be
replaced by
\[
 (x-p)\cdot\nabla R_V(x)\geq0
 \quad\hbox{or, respectively,}\quad
 D(R_V\circ f)(w)[w]\geq0.
\]
No boundary regularity beyond the hypotheses of Theorem \ref{thm:main}, nor a
uniform positive lower bound for $V$ on $\Omega$, is needed for this conclusion.

\bigskip
\bigskip

\section{Preliminaries.}
Let $g:\om\to \D$ a conformal bijection and assume $g(p)=0$ for some $p\in \om$. Let $f=g^{-1}:\D\to\Omega$, be
its inverse, so that $f(0)=p$ and recall \eqref{eq:robin-transform}. We will use this well known fact,
\begin{proposition}\label{prop:quadratic}
For any conformal map $f:\D\to\Omega$, one has
\begin{equation}\label{eq:critical-equivalence}
 D\RR(0)=0
 \quad\Longleftrightarrow\quad f''(0)=0.
\end{equation}
\end{proposition}
\begin{proof}
Use $\partial_w=\tfrac12(\partial_x-i\partial_y)$, $\partial_{\overline{w}}=\tfrac12(\partial_x+i\partial_y)$ for $w=x+iy$ and recall that, since $R$ is real,
we have $\pa_{\overline{w}}R=\overline{\pa_w R}$. Thus $D\RR(0)=0$ $\iff$ $\pa_w \RR(0)=0$.
Differentiating \eqref{eq:robin-transform}, we obtain
\begin{equation}\label{eq:RobD}
 4\pi\partial_w \RR(w)
 =\frac{2\overline w}{1-|w|^2}
   -\frac{f''(w)}{f'(w)},
\end{equation}
which at the origin becomes
\[
 4\pi\partial_w \RR(0)
 =-\frac{f''(0)}{f'(0)}.
\]
The desired conclusion follows since $f'(0)\neq 0$. \finedim
\end{proof}

\bigskip
\bigskip

The next result(\cite{AT,CHe}) provides a necessary condition, which is \eqref{eq:centered-estimate} above,
for $\om$ to be convex in terms of a Riemann map $f:\D\to \om$.
We prove it here for the sake of completeness and remark that,
as shown in section \ref{app:3}, there are non star-shaped domains which satisfy \eqref{eq:centered-estimate}.
\begin{lemma}\label{lem:distortion}
Let $f:\D\to \mathbb{C}$ be conformal with convex image $\om=f(\D)$. If $f''(0)=0$, then \eqref{eq:centered-estimate} is satisfied.
\end{lemma}
\proof\\ It is well known (see for example \cite{N} pg. 224) that $\om$ is convex if and only if
\begin{equation*}
\mbox{Re}\left[1+ \frac{f''(w)}{f'(w)}\,w \right]\geq 0,\quad |w|<1.
\end{equation*}
Defining
\begin{equation*}
 p(w):=1+w\frac{f''(w)}{f'(w)},
\end{equation*}
we have that $\re p$ is harmonic and non negative in $\D$. Therefore, since $p(0)=1$,
by the maximum principle
\begin{equation*}
 \re p(w)>0\qquad w\in\D.
\end{equation*}
We use the classical mapping from the right-half plane to the unite disk and define
\begin{equation*}
 \phi(w):=\frac{p(w)-1}{p(w)+1}
 =\frac{w f''(w)}{2f'(w)+w f''(w)}
\end{equation*}
which therefore is holomorphic in $\D$ and, since $\re p(w)> 0$, satisfies $|\phi(w)|<1$.
Moreover,
\[
 p(0)=1,\qquad p'(0)=\frac{f''(0)}{f'(0)}=0,
\]
so that
\begin{equation}\label{eq:double-zero}
 \phi(0)=\phi'(0)=0.
\end{equation}
By \eqref{eq:double-zero}, the function $\phi(w)/w^2$ extends holomorphically through $0$ and on $|w|=R<1$ its modulus is at most
$R^{-2}$. The maximum-modulus principle, gives $|\phi(w)|/|w|^2\leq R^{-2}$, $0<|w|<R$, whence as $R\nearrow1$ we have
$$
|\phi(w)|\leq |w|^2,\quad w\in \D.
$$
Using $p=(1+\phi)/(1-\phi)$, we obtain
\begin{align*}
 \re p(w)
 =\frac{1-|\phi(w)|^2}{|1-\phi(w)|^2}\leq\frac{1+|\phi(w)|}{1-|\phi(w)|}\leq\frac{1+|w|^2}{1-|w|^2},
\end{align*}
and subtracting $1$ we have \eqref{eq:centered-estimate}.
\finedim

\bigskip
\bigskip

\section{The proof of Theorem \ref{thm:main}.}
In this section we prove Theorem \ref{thm:main}.\\
{\it The proof of Theorem \ref{thm:main}.}\\
We discuss the class $\mathfrak{R}*$ first.\\
Recall that (see section \ref{app:3}) $f''(0)=0$ and consequently, in view of Proposition \ref{prop:quadratic},
that $w=0$ is a critical point of $\RR(w)$. Assume w.l.o.g. that $f(0)=0$ and let
$g=f^{-1}:\om\mapsto \D$ be the inverse univalent map such that $g(0)=0$. Thus, recalling \eqref{eq:Green} and \eqref{eq:Robin-formula},
$H_{N}$ takes the form,
\begin{align*}
&8\pi H_{N}(z_1,\dots,z_N)=\\
&-4A\sum_{i=1}^{N}\log{\left(\frac{1-|g(z_i)|^2}{|g'(z_i)|}\right)}m_i^2-4B\sum_{i \neq j}^{N}\log{|1-g(z_i)\ov{g}(z_j)|}m_im_j+\\
&4B\sum_{i \neq j}^{N}\log{|g(z_i)-g(z_j)|}m_im_j.
\end{align*}
Since $f=g^{-1}: \D\mapsto \om$ is univalent, we conclude that
$(\eta_1,\dots,\eta_N)\in \om_N$ is a critical point for $H_{N}$ if and only if
$(\xi_1,\dots,\xi_N)=(g(\eta_1),\dots,g(\eta_N))\in \D_N$
is a critical point for
$$
\mathcal{H}_{N}(w_1,\dots,w_N):=H_{N,\om,\underline{m}}(f(w_1),\dots,f(w_N)).
$$
On the other side we have:
\begin{align*}
&8\pi\mathcal{H}_{N}(w_1,\dots,w_N)=\\
&-4A\sum_{i=1}^{N}\log{[\left(1-|w_i|^2\right)|(f'(w_i))|]}m_i^2-4B\sum_{i \neq j}^{N}\log{|1-w_i\ov{w}_j|}m_im_j+\\
&4B\sum_{i \neq j}^{N}\log{|w_i-w_j|}m_im_j=\\
&-4A\sum_{i=1}^{N}\log{|(f'(w_i))|}m_i^2+8\pi H_{N,\D,\underline{m}}(w_1,\dots,w_N),
\end{align*}
where $H_{N,\D,\underline{m}}$ is the Kirchhoff-Routh $N$-function on $\D_N$, that is
\begin{align}\label{F0}
& 8\pi H_{N,\D,\underline{m}}(w_1,\dots,w_N)=\\
& -4A\sum_{i=1}^{N}\log{(1-|w_i|^2)}m_i^2-4B\sum_{i \neq j}^{N}\log{|w_i\ov{w}_j-1|}m_im_j+4B\sum_{i \neq j}^{N}\log{|w_i-w_j|}m_im_j.\nonumber
\end{align}
At this point let $(\eta_1,\dots,\eta_N)\in \om_N$ be any point and $(\xi_1,\dots,\xi_N)=(g(\eta_1),\dots,g(\eta_N))\in \D_N$.
For any $\eps$ small enough, let us define
$$
\widetilde{h}_{\om}(t)=8\pi\mathcal{H}_{N}(e^t\xi_1,\dots,e^t\xi_N),\qquad t\in(-\eps,\eps).
$$
Thus, in view of \eqref{F0}, we have,
\begin{align*}
&8\pi \sum\limits_{j=1}^N
\left(\dfrac{\pa \mathcal{H}_{N}}{\pa w_j}(\xi_1,\dots,\xi_N)\xi_j+
\dfrac{\pa \mathcal{H}_{N}}{\pa \ov{w}_j}(\xi_1,\dots,\xi_N)\ov{\xi}_j\right)=\frac{d}{dt}\widetilde{h}_{\om}(0)=\\
&-2{A}\sum_{i=1}^{N}\left(\frac{f''(\xi_i)}{f'(\xi_i)}\xi_i+\overline{\frac{f''(\xi_i)}{f'(\xi_i)}\xi_i}\right)m_i^2+
4A\sum_{i=1}^{N}\frac{2|\xi_i|^2}{1-|\xi_i|^2}m_i^2-4B\sum_{i \neq j}^{N}\frac{|\xi_i|^2|\xi_j|^2-1}{\left|\xi_i\ov{\xi}_j-1\right|^{2}}m_im_j=\\
&-4A\sum_{i=1}^{N}\mbox{Re}\left[ \frac{f''(\xi_i)}{f'(\xi_i)}\xi_i \right]m_i^2
+4A\sum_{i=1}^{N}\frac{2|\xi_i|^2}{1-|\xi_i|^2}m_i^2+4B\sum_{i \neq j}^{N}\frac{1-|\xi_i|^2|\xi_j|^2}{\left|\xi_i\ov{\xi}_j-1\right|^{2}}m_im_j.
\end{align*}

At this point, since $\om\in \mathfrak{R}*$, the sum of the first two terms is nonnegative,
while the last term is strictly positive, implying that $\frac{d}{dt}\widetilde{h}_{\om}(0)>0$. In particular we deduce that there can be no critical points,
neither for $\mathcal{H}_{N}$ nor for ${H}_{N}$.\\

\bigskip
\noindent
Next, we discuss the class $\mathfrak{R}$.\\
We use a Riemann map $f:\D\to \om$ with $f(0)=p$, and define
$$
\psi(w)=\frac{f(w)-p}{f'(w)}.
$$
The inverse of $f$ is denoted $g=f^{-1}:\om\to \D$, implying from \eqref{eq:Green}
that, for $u\neq v$ in $\D$,
\begin{equation}\label{eq:disk-green}
G(f(u),f(v))=G_\D(u,v):=\frac1{2\pi}\log\left|\frac{1-u\overline v}{u-v}\right|.
\end{equation}
Fix any $(\eta_1,\ldots,\eta_N)\in \Omega_N$ and set
\[
\eta_i(t)=p+e^t(\eta_i-p),\qquad \xi_i=f^{-1}(\eta_i).
\]
Thus $\xi_i(t):=f^{-1}(\eta_i(t))$ is well defined for any $t$ small enough, and
\begin{equation}\label{eq:velocities}
\dot \xi_i(0)=\frac{\eta_i-p}{f'(\xi_i)}=\psi(\xi_i),
\end{equation}
\begin{equation}\label{eq:self-derivative}
\left.\frac{d}{dt}\right|_{t=0}R(\eta_i(t))
=(\eta_i-p)\cdot\nabla R(\eta_i).
\end{equation}

For any differentiable injective curves $u(t)\neq v(t)$ in $\D$,
differentiating \eqref{eq:disk-green} with respect to the real parameter $t$
gives
\[
\frac{d}{dt}G_\D(u(t),v(t))
=-\frac1{2\pi}\re \left[
\frac{\dot u-\dot v}{u-v}
+
\frac{\dot u\,\overline v+u\,\overline{\dot v}}{1-u\overline v}
\right].
\]
Applying this formula with \eqref{eq:velocities} yields
\begin{equation}\label{eq:pair-derivative}
\left.\frac{d}{dt}\right|_{t=0}
G_\Omega(\eta_i(t),\eta_j(t))
=-\frac1{2\pi} Q(\xi_i,\xi_j;\psi),\qquad i\neq j,
\end{equation}
where, for any holomorphic function $k$ in $\D$, we set
\begin{equation}\label{eq:Q-definition}
Q(u,v;k)=\re \left[
\frac{k(u)-k(v)}{u-v}
+
\frac{k(u)\overline v+u\,\overline{k(v)}}{1-u\overline v}
\right].
\end{equation}

We will need the following Lemma.
\begin{lemma}\label{lem:interact}
Let $Q(u,v;\psi)$ be defined in \eqref{eq:Q-definition}. Then,
\begin{equation}\label{eq:Q-lower-bound}
Q(u,v;\psi)\geq
\frac{1-|u|}{1+|u|}\,
\frac{1-|v|}{1+|v|}.
\end{equation}
\end{lemma}

Once \eqref{eq:Q-lower-bound} is granted, we conclude the proof just observing that, combining \eqref{eq:classR} and \eqref{eq:Q-lower-bound},
\begin{align*}
& \left.\frac{\mathrm d}{\mathrm dt}\right|_{t=0}
\!\!\! H_{N,\om,\underline{m}}\bigl(p+e^t(\eta_1-p),\ldots,p+e^t(\eta_N-p)\bigr)\\
&= A\sum_{i=1}^N m_i^2(\eta_i-p)\cdot\nabla R(\eta_i)
  +\frac{B}{2\pi}\sum_{i\neq j}
        m_im_j Q(\xi_i,\xi_j;\psi)\notag\\
&\geq\frac{B}{2\pi}\sum_{i\neq j}m_im_j
\frac{1-|\xi_i|}{1+|\xi_i|}\,
\frac{1-|\xi_j|}{1+|\xi_j|}>0.
\end{align*}
Therefore, since
\begin{align*}
&\sum\limits_{j=1}^N
\left(\dfrac{\pa {H}_{N,\om,\underline{m}}}{\pa z_j}(\eta_1,\dots,\eta_N)(\eta_j-p)+
\dfrac{\pa{H}_{N,\om,\underline{m}}}{\pa \ov{z}_j}(\eta_1,\dots,\eta_N)(\ov{\eta}_j-\ov{p})\right)=\\
& \left.\frac{\mathrm d}{\mathrm dt}\right|_{t=0}
\!\!\! H_{N,\om,\underline{m}}\bigl(p+e^t(\eta_1-p),\ldots,p+e^t(\eta_N-p)\bigr)
\end{align*}
no $(\eta_1,\cdots,\eta_N)\in\om_N$ can be a critical point of $H_{N,\om,\underline{m}}$.\\

\noindent
Thus we are left with the proof of Lemma \ref{lem:interact}.\\
\emph{The Proof of Lemma \ref{lem:interact}.}\\
This is based on the following Lemma whose proof is postponed to section \ref{app:2}.
\begin{lemma}\label{lem:starshape}
Let $\Psi(w)=\frac{\psi(w)}{w}$. Then
\begin{equation}\label{eq:positive-real-part}
{
\re \Psi(re^{i\theta})
\geq\frac{1-r^2}{r}\tfrac12\log[(1+r)/(1-r)]>0,
\qquad 0<r<1.
}
\end{equation}
\end{lemma}
Fix $0<\rho<1$ and set
\[
\Psi_\rho(w)=\Psi(\rho w)\quad \mbox{and}\quad \sigma_\rho(w)=\re \left.\Psi(\rho w)\right|_{|w|=1}.
\]
The function $\Psi_\rho$ is holomorphic on $|w|<1/\rho$ and by \eqref{eq:positive-real-part} we have,
\begin{equation}\label{eq:mass}
\sigma_\rho(\zeta)>0,\;\zeta=e^{i\theta},
\qquad \int_{\partial\D}\sigma_\rho(\zeta)\,\frac{d\theta}{2\pi}=1,
\end{equation}
where the integral equality follows from the mean-value property and $\Psi_\rho(0)=1$.
For $w\in\D$, we use the well known Herglotz representation formula,
\begin{equation}\label{eq:schwarz-integral}
\Psi_\rho(w)=
\int_{\partial\D}\frac{\zeta+w}{\zeta-w}
\,\sigma_\rho(\zeta)\,\frac{d\theta}{2\pi}.
\end{equation}
To verify this formula, write
$\Psi_\rho(w)=1+\sum_{n\geq1}c_nw^n$, whose series converges uniformly on
$\overline\D$, and expand
\[
\sigma_\rho(\zeta)
=1+\frac12\sum_{n\geq1}
\left(c_n\zeta^n+\overline{c_n}\zeta^{-n}\right),
\qquad
\frac{\zeta+z}{\zeta-z}
=1+2\sum_{n\geq1}z^n\zeta^{-n}.
\]
Termwise integration on $\partial\D$ gives
\eqref{eq:schwarz-integral}.

For $|\zeta|=1$, let
\[
k_\zeta(w)=w\frac{\zeta+w}{\zeta-w},
\qquad
\mathcal P_u(\zeta)=\frac{1-|u|^2}{|\zeta-u|^2}.
\]
We claim that,
\begin{equation}\label{eq:elementary-kernel}
Q(u,v;k_\zeta)=\mathcal P_u(\zeta)\mathcal P_v(\zeta).
\end{equation}
Replacing $(u,v)$ by
$(U,V):=(\overline\zeta u,\overline\zeta v)$, since $k_\zeta(\zeta w)=\zeta k_1(w)$, a straightforward evaluations shoes that \eqref{eq:elementary-kernel}
takes the form
$$
Q(U,V;k_1)=\mathcal P_U(1)\mathcal P_V(1).
$$
Therefore it suffices to check \eqref{eq:elementary-kernel} for $\zeta=1$. Put,
\[
\alpha=\frac1{1-u},\qquad \beta=\frac1{1-v}.
\]
Using $k_1(w)=2w/(1-w)-w$, direct simplification gives
\[
\frac{k_1(u)-k_1(v)}{u-v}=2\alpha\beta-1,
\qquad
\frac{k_1(u)\overline v+u\,\overline{k_1(v)}}{1-u\overline v}
=2(\alpha-1)(\overline\beta-1).
\]
Therefore
\begin{align*}
Q(u,v;k_1)
&=4\re \alpha\re \beta-2\re \alpha-2\re\beta+1\\
&=(2\re \alpha-1)(2\re \beta-1)=\frac{1-|u|^2}{|1-u|^2}\,
  \frac{1-|v|^2}{|1-v|^2},
\end{align*}
which proves \eqref{eq:elementary-kernel}.\\
At this point, observe that multiplication of \eqref{eq:schwarz-integral} by $w$ expresses
$$
\psi_\rho:=w\Psi_\rho(w)
$$
as the integral of $k_\zeta$ against the real measure $\sigma_\rho\,\frac{d\theta}{2\pi}$, that is
$$
\psi_\rho(w)=w\Psi_\rho(w)=\int_{\partial\D}\,k_\zeta(w)\sigma_\rho(\zeta)\frac{d\theta}{2\pi}.
$$
Thus, since $\sigma_\rho$ is real, we can write
\begin{align*}
Q(u,v;\psi_\rho)=&\re \int_{\partial\D}\left[
\frac{k_{\zeta}(u)-k_{\zeta}(v)}{u-v}+
\frac{k_{\zeta}(u)\overline v+u\,\overline{k_{\zeta}(v)}}{1-u\overline v}
\right]\sigma_\rho(\zeta)\,\frac{d\theta}{2\pi}\\
=& \int_{\partial\D}\re \left[
\frac{k_{\zeta}(u)-k_{\zeta}(v)}{u-v}+
\frac{k_{\zeta}(u)\overline v+u\,\overline{k_{\zeta}(v)}}{1-u\overline v}
\right]\sigma_\rho(\zeta)\,\frac{d\theta}{2\pi}\\
=& \int_{\partial\D} Q(u,v;k_{\zeta})\sigma_\rho(\zeta)\,\frac{d\theta}{2\pi}.
\end{align*}

Therefore, we deduce from \eqref{eq:elementary-kernel} that,
\begin{equation}\label{eq:kernel-integral}
 Q(u,v;\psi_\rho)
=\int_{\partial\D}
\mathcal P_u(\zeta)\mathcal P_v(\zeta)
\,\sigma_\rho(\zeta)\,\frac{d\theta}{2\pi}.
\end{equation}
Remark that this integral representation is closely related to the Loewner-Hadamard variational formula, see Theorem 4 in \cite{RS}
and Lemma 3.1 in \cite{VW}. We obtain the representation here directly from the Herglotz formula and an algebraic identity.\\
However, for $|\zeta|=1$,
\[
\mathcal P_u(\zeta)
\geq\frac{1-|u|^2}{(1+|u|)^2}
=\frac{1-|u|}{1+|u|},
\]
and consequently, using \eqref{eq:mass} in \eqref{eq:kernel-integral} gives
\[
 Q(u,v;\psi_\rho)
\geq\frac{1-|u|}{1+|u|}\,
\frac{1-|v|}{1+|v|}.
\]
Remark that $\sigma_\rho>0$ is a consequence of \eqref{eq:positive-real-part}.
For the fixed interior points $u,v$, we have
${\psi_\rho}(u)\to {\psi}(u)$ and ${\psi_\rho}(v)\to {\psi}(v)$ as $\rho\uparrow1$, whence
passing to the limit proves \eqref{eq:Q-lower-bound}.
\finedim

\bigskip
\bigskip

\section{\bf Some properties of the Robin$*$ class. Non star-shaped domains.}\label{app:3}
We first prove some general properties of the Robin class and then provide some examples.

\begin{proposition}\label{pro:4.1}$\,$\\
If $\om$ is convex then $\om\in \mathfrak{R}*$. Moreover, if $\om\in \mathfrak{R}*$, then:\\
(a)  $f''(0)=0$ and $w=0$ is a critical point of $\RR(w)=R(f(w))$;\\
(b)  if the strict inequality holds in \eqref{eq:centered-estimate} away from $w=0$, then $p=f(0)$ is the unique critical point of $R(z)$;\\
(c)  $p$ is the unique minimum point and also the unique local minimum point of $R(z)$;\\
(d)  if $R$ admits any critical point other than $p$, then it must be degenerate.
\end{proposition}
\proof$\,$
In the rest of the proof, we will need the following,\\
{\bf Claim.} {\it Let $f:\D\to\om$ be a conformal bijection onto a bounded domain, and
let
\[
\RR(w)=R(f(w))
=-\frac{1}{2\pi}\log\!\bigl((1-|w|^2)|f'(w)|\bigr).
\]
Then
\[
\lim_{r\nearrow1}\ \inf_{\theta\in[0,2\pi]}
\RR(re^{i\theta})=+\infty.
\]
Equivalently, $\RR(w)\to+\infty$ as $|w|\nearrow1$.
In particular, $R$ attains its global minimum at some point of $\om$.}

\emph{Proof of Claim.}
For $w\in\D$ set $a=f(w)$ and
$d_{\om}(a)=\operatorname{dist}(a,\partial\om)$.
Consider the disk automorphism
\[
\varphi_w(\xi)=\frac{w+\xi}{1+\overline{w}\xi},
\qquad\xi\in\D,
\]
and put $F_w=f\circ\varphi_w$. Then $F_w(0)=a$ and
$|F_w'(0)|=(1-|w|^2)|f'(w)|$.
By the Koebe one-quarter theorem,
\[
B\!\left(a,\frac{|F_w'(0)|}{4}\right)\subset\om,
\]
so
\begin{equation}\label{eq:koebe}
(1-|w|^2)|f'(w)|\leq4d_{\om}(f(w)).
\end{equation}

We now show that the distance on the right tends to zero
{uniformly in the angular variable}. For any $\delta>0$,
consider
\[
K_\delta=\{a\in\om:d_{\om}(a)\geq\delta\}.
\]
The set $K_\delta$ is compact in $\om$
and $f^{-1}(K_\delta)$ is a compact subset
of $\D$. Hence it is contained in $\{|w|\leq r_\delta\}$ for some
$r_\delta<1$.
Consequently,
\[
|w|>r_\delta\quad\Longrightarrow\quad
 d_{\om}(f(w))<\delta.
\]
Thus
\begin{equation}\label{eq:distance}
\sup_{\theta\in[0,2\pi]}
 d_{\om}(f(re^{i\theta}))\longrightarrow0
\qquad\text{as }r\nearrow1.
\end{equation}
By the conformal formula for $\RR$ and~\eqref{eq:koebe},
\[
\RR(w)\geq-\frac{1}{2\pi}\log\bigl(4d_{\om}(f(w))\bigr).
\]
In particular,
\[
\inf_{\theta\in[0,2\pi]}\RR(re^{i\theta})
\geq-\frac{1}{2\pi}\log\!\left(
4\sup_{\theta\in[0,2\pi]}d_{\om}(f(re^{i\theta}))
\right)\longrightarrow+\infty,
\]
which proves the uniform boundary blow-up. Therefore, in particular $\RR$ attains its global minimum and the same holds for $R$ on $\om$.
\finedim

\medskip

At this point, observe that, in view of the Claim, $R$ admits an interior minimum point $p$. Putting $f(0)=p$,
Proposition \ref{prop:quadratic} gives $f''(0)=0$ and then Lemma \ref{lem:distortion} shows that if $\om$ is convex
\eqref{eq:centered-estimate} holds true.\\

Next we assume $\om\in \mathfrak{R}*$, with $f$ satisfying $f(0)=p$, and first show that $f''(0)=0$. In fact, let $c_0=f''(0)/f'(0)$ and assume $c_0\neq 0$.
Thus,
\[
\re\!\left(w\frac{f''(w)}{f'(w)}\right)=\re(c_0w)+O(|w|^2),
\]
and putting $w=r\overline c_0/|c_0|$, then the l.h.s. of \eqref{eq:centered-estimate} is $|c_0|r+O(r^2)$, while
the r.h.s. would be $O(r^2)$ for $r$ small, which is a contradiction. Consequently, in view of Proposition \ref{prop:quadratic},
$w=0$ is a critical point of $R(f(w))$. This proves \emph{(a)}.\\

Next we prove \emph{(b)}. Recall that,
$$
\RR(w)=R(f(w))=-\frac1{2\pi}\log\!\left((1-|w|^2)|f'(w)|\right), \qquad w\in\D,
$$
which gives,
\begin{equation*}
{\quad
2\pi D\RR(w)[w]
=\frac{2|w|^2}{1-|w|^2}
-\re \!\left(w\frac{f''(w)}{f'(w)}\right),
\quad}
\end{equation*}
and consequently by the strict inequality in \eqref{eq:centered-estimate},
\begin{equation}\label{eq:pos}
D\RR(w)[w]>0,\qquad w\in\D\setminus\{0\}.
\end{equation}
Thus, for $w=re^{i\theta}$ with $0<r<1$,
\begin{equation}\label{eq:monotone}
\frac{\dd}{\dd r}\RR(re^{i\theta})
=D\RR(re^{i\theta})[e^{i\theta}]
=\frac1r D\RR(w)[w]>0,
\end{equation}
implying that $r\mapsto \RR(re^{i\theta})$ is strictly increasing for every
fixed $\theta$. Since $\RR$ is continuous at $0$,
\begin{equation*}
\RR(w)>\RR(0),\qquad\text{for every }w\in\D\setminus\{0\}.
\end{equation*}
As $f$ is a bijection, this is equivalent to
$R(z)>R(p)$ for all $z\neq p$ in $\om$.
Therefore $p$ is a strict global minimum of the differentiable
function $R$, so $DR(p)=0$. Suppose $z_0=f(w_0)\neq p$ were a critical point of $R$.
Thus $DR(z_0)=0$ and consequently,
\[
D\RR(w_0)[v]=DR(f(w_0))[f'(w_0)v]=0,
\qquad\text{for every }v\in\mathbb{C}.
\]
In particular, $D\RR(w_0)[w_0]=0$ which, since $w_0\neq 0$, contradicts \eqref{eq:pos}.
Hence $p$ is the only critical point of $R$.\\

We are left with the proof of \emph{(c)} and \emph{(d)} and we adopt the same notations as in \emph{(b)}. Thus, in particular as in \eqref{eq:monotone}
we have,
\begin{equation*}
\frac{\dd}{\dd r}\RR(re^{i\theta})
=D\RR(re^{i\theta})[e^{i\theta}]
=\frac1r D\RR(w)[w]\geq 0.
\end{equation*}
Since every $w\in\D$ lies on these radii, we have that
\begin{equation*}
\RR(w)\geq \RR(0),\qquad\text{for every }w\in\D,
\end{equation*}
whence $w=0$ is a global minimum of $\RR$.

At this point we argue by contradiction. Suppose $w_0=r_0e^{i\theta_0}\neq 0$ were another global minimum of $\RR$.
Then $\RR(w_0)=\RR(0)$ and by monotonicity,
\[
\RR(0)\leq \RR(re^{i\theta_0})\leq \RR(r_0e^{i\theta_0})=\RR(0)
\qquad 0\leq r\leq r_0.
\]
Thus $r\mapsto \RR(re^{i\theta_0})$ is constant on the interval
$(0,r_0)$. By real analyticity, it is constant on the entire connected
interval $(0,1)$. This contradicts the Claim.
Therefore $w_0$ cannot exist, and $w=0$ is the unique global
minimizer of $\RR$. The same argument shows that $w=0$ is also the unique local
minimizer of $\RR$, otherwise $r\mapsto \RR(re^{i\theta_0})$ should be constant on a nonempty open
interval, which by real analyticity should be again (0,1), contradicting the Claim, in this case as well. Thus \emph{(c)} is proved.\\

Finally we prove \emph{(d)}. Let $w_0\neq0$ be a critical point of $\RR(w)$, thus $2\pi D\RR(w_0)[w_0]=0$. However $D\RR(w)[w]\geq0$
from \eqref{eq:centered-estimate}, therefore, $D (D\RR(w_0)[w_0])=0$, which takes the form,
\[
D (D\RR(w_0)[w_0])=D^2\RR(w_0)\cdot w_0+D \RR(w_0)=0.
\]
Therefore,
\begin{equation}\label{eq:degenerate}
D^2\RR(w_0)\cdot w_0=0,
\end{equation}
and since $w_0\neq 0$, the Hessian of $\RR$ must be singular at $w_0\neq 0$.
\finedim

\bigskip

\subsection{Examples about $\mathfrak{R}*$}$\,$\\
It is not too difficult construct non convex domains which are in $\mathfrak{R}*$. For example
let
\begin{align*}
f_\al(w)=\int_0^{w}e^{\al\xi^2}d\xi,\qquad \frac12<\al<1,
\end{align*}
then, as far as $\al>\frac12$ and $r>1/\sqrt{2\al}$,
\begin{align*}
\re \left.\left(1 + w\frac{f''_\al(w)}{f'_\al(w)}\right)\right|_{w= i r}=1-2\al r^2<0,
\end{align*}
implying that $f_{\al}$ maps $\D$ to a non convex domain. On the other side,
since $\frac{f''_\al(w)}{f'_\al(w)}=2\al w$, we have
\begin{align*}
\re\left(w\frac{f''_\al(w)}{f'_\al(w)}\right)=2\al\re(w^2)\leq \frac{2|w|^2}{1-|w|^2},
\end{align*}
which is \eqref{eq:centered-estimate}, whence $\om\in \mathfrak{R}*$.\\

\begin{figure}[t]
\centering
\includegraphics[width=.48\textwidth]{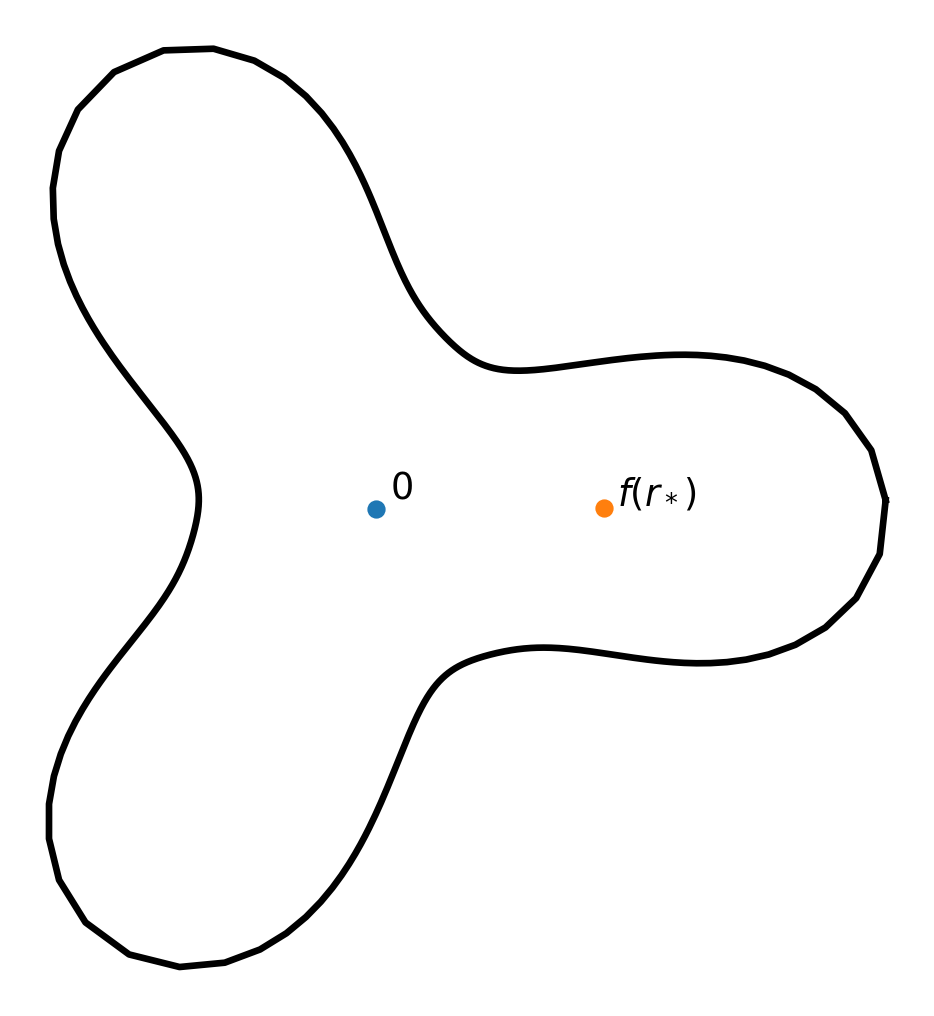}
\caption{A typical domain in the family $\Omega_\eps=f_\eps(\D)$, here
plotted for a small parameter $\eps=10^{-3}$. The point $0$ is the unique
critical point of the Robin function, while the marked point $f_\eps(r_*)$
with $r_*=\sqrt{2/3}$ is the point at which condition~\textup{(L)} is
violated.}
\label{fig:ploteps}
\end{figure}

More interestingly from our point of view, we exhibit a family of star-shaped domains in
$\mathfrak{R}$, whose Robin function has only one critical point, which is the unique minimum and is also non degenerate, which nevertheless
are not in $\mathfrak{R}*$.\\
Set
\begin{equation}\label{eq:parameters}
 r_*=\sqrt{\frac23},\qquad
 y(z)=\left(\frac z{r_*}\right)^3,\qquad
 B(y)=-13y+20y^2-8y^3.
\end{equation}
For $\eps>0$ define
\begin{equation}\label{eq:polynomials}
 \widehat v_\eps(z)=1-\frac12y(z)+i\eps B(y(z)),
 \qquad
 \lambda_\eps=1-\eps^2,
 \qquad
 v_\eps(z)=(1-\lambda_\eps)+\lambda_\eps\widehat v_\eps(z).
\end{equation}
The final map is
\begin{equation}\label{eq:construct-f}
 {f_\eps(z)=z\exp\left[
       \int_0^z\frac{1/v_\eps(\zeta)-1}{\zeta}\,d\zeta
                         \right],\qquad \Omega_\eps=f_\eps(\D).}
\end{equation}
It can be shown that, for any $\eps$ small enough, \eqref{eq:classR} is satisfied with $p=0$, $x\cdot \nu(x)>0$ for all $x\in \pa\om_\eps$,
$p=0$ is the unique minimum and $D^2R_c(0)=\frac1\pi I$ and $\om_\eps$ is star-like, while no conformal bijection from $\D$ to $\om_\eps$
satisfies \eqref{eq:centered-estimate}.
We do not provide all the details of the proof, just remark that the integrand in~\eqref{eq:construct-f} is holomorphic on $|z|<R$,
including at $0$, because $v_\eps(z)=1+O(z^3)$. Hence $f_\eps$ is
holomorphic there, $f_\eps(0)=0$, $f_\eps'(0)=1$, and logarithmic
differentiation gives
\begin{equation}\label{eq:starlike}
 \frac{zf_\eps'(z)}{f_\eps(z)}=\frac1{v_\eps(z)},
 \qquad \re\frac{zf_\eps'(z)}{f_\eps(z)}>0.
\end{equation}
The classical analytic starlikeness criterion implies that $f_\eps$ is univalent on
$|z|<R$ and that $f_\eps(\D)$ is star-shaped about $0$, see \cite{pom}.
Moreover, $f_\eps'(z)=f_\eps(z)/(zv_\eps(z))\neq0$ for $z\neq0$, and
$f_\eps'(0)=1$. Consequently, $\theta\mapsto f_\eps(e^{i\theta})$ is an
injective analytic parametrization with nonzero velocity. Therefore
$\Omega_\eps$ is bounded, star-shaped, and has a regular analytic Jordan boundary. Moreover \eqref{eq:centered-estimate} fails to be satisfied
near $z=r_*$. A Plot of $\om_\eps$ is drawn in Fig. \ref{fig:ploteps}, see \S \ref{app:plotR*}.

\subsection{Dumbbell type and non star-shaped domains in $\mathfrak{R}*$.}
\begin{figure}[t]
\centering
\begin{minipage}[t]{0.48\textwidth}
\centering
\includegraphics[width=\linewidth]{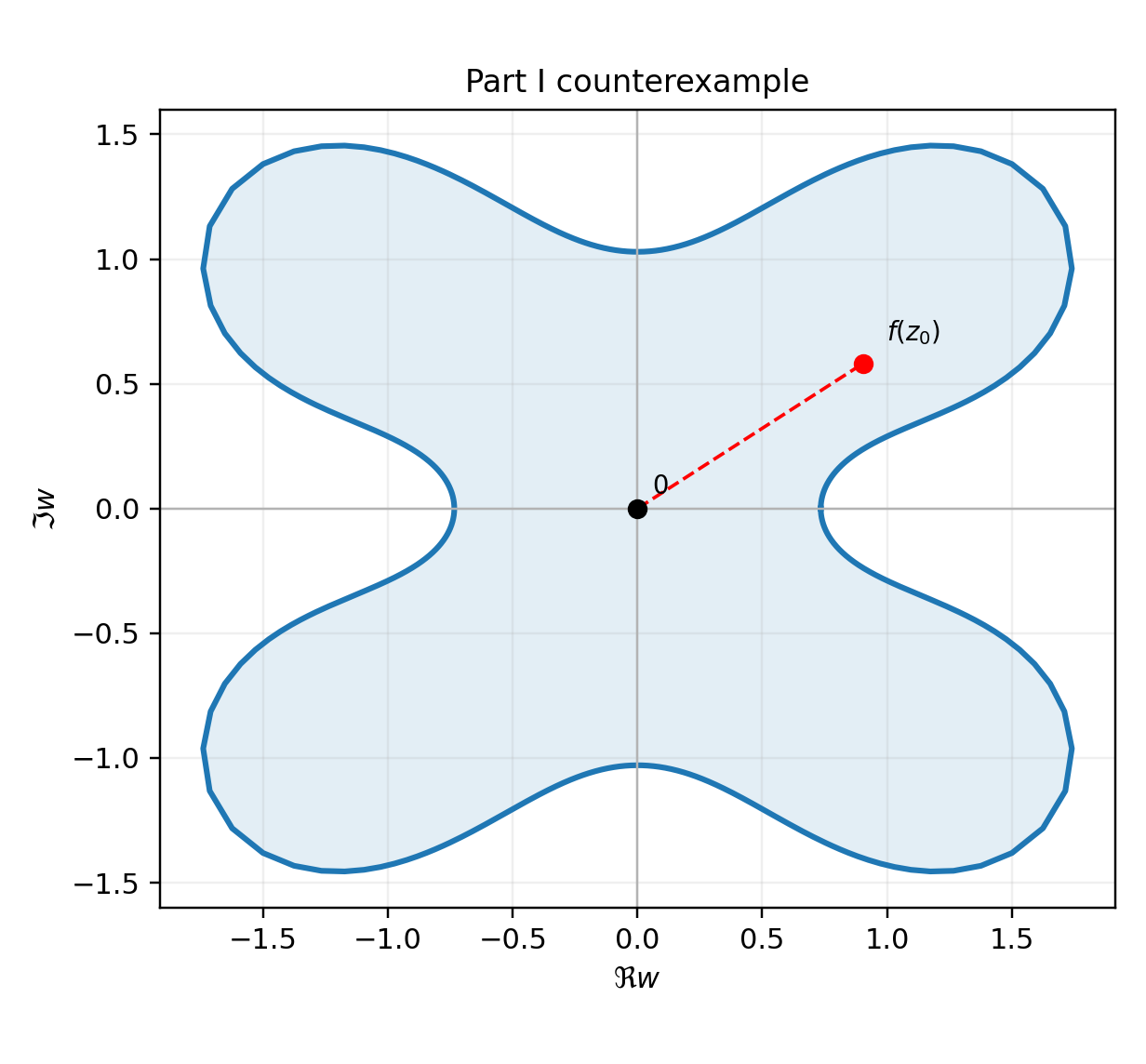}
\medskip

\includegraphics[width=\linewidth]{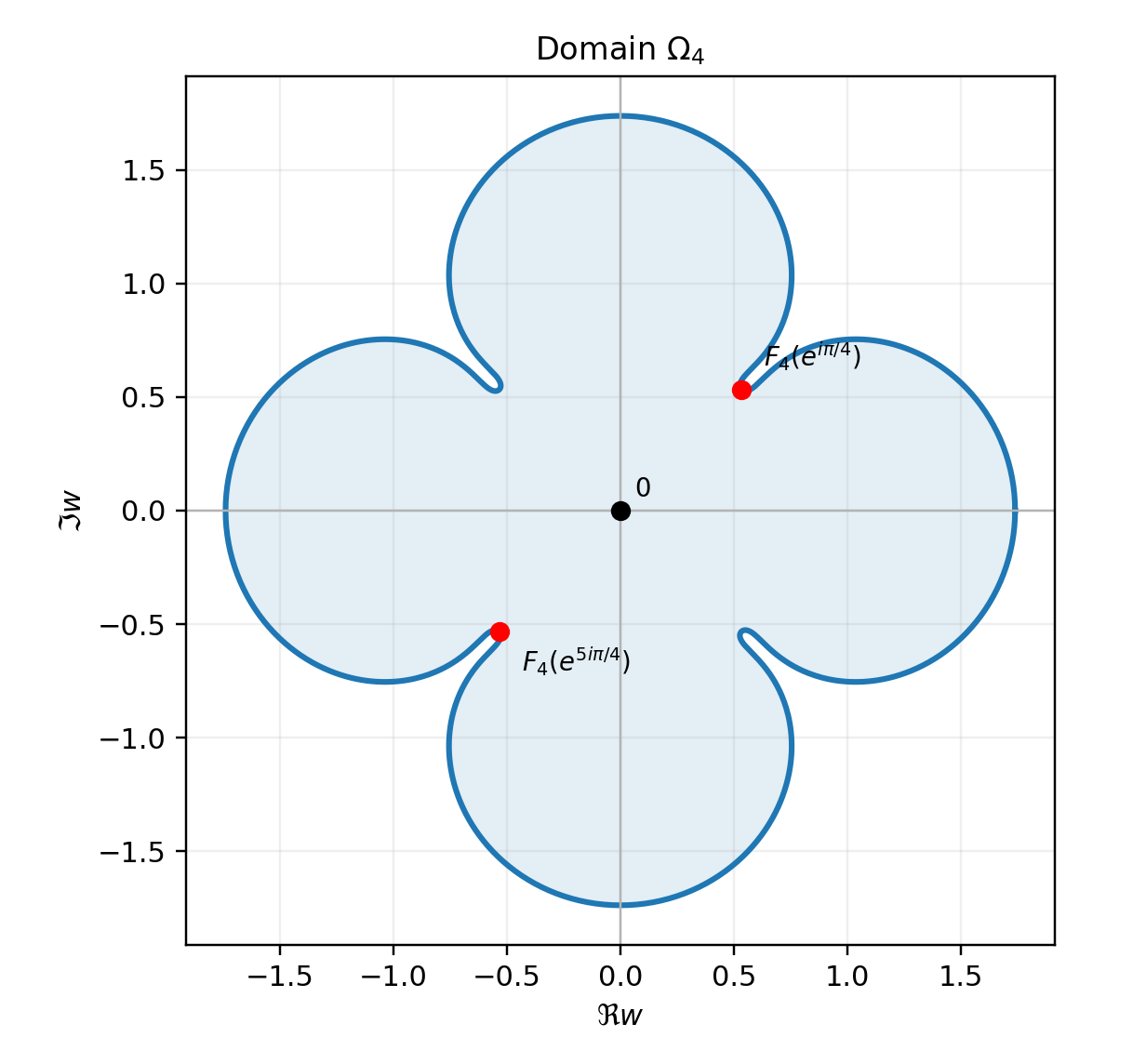}
\caption{Two domains which satisfy \eqref{eq:centered-estimate}, which fail to satisfy \eqref{eq:classR}.
Upper plot: the domain $\om_2$ satisfies \eqref{eq:centered-estimate}, it is star-shaped with respect to $0$
but it fails to satisfy \eqref{eq:classR}.
Lower plot: the domain $\Omega_4$, satisfies \eqref{eq:centered-estimate} with strict inequality, the Robin function admits a unique
critical point, but it is not starshaped.}
\label{fig:plot4}
\end{minipage}\hfill
\begin{minipage}[t]{0.48\textwidth}
\centering
\includegraphics[width=\linewidth]{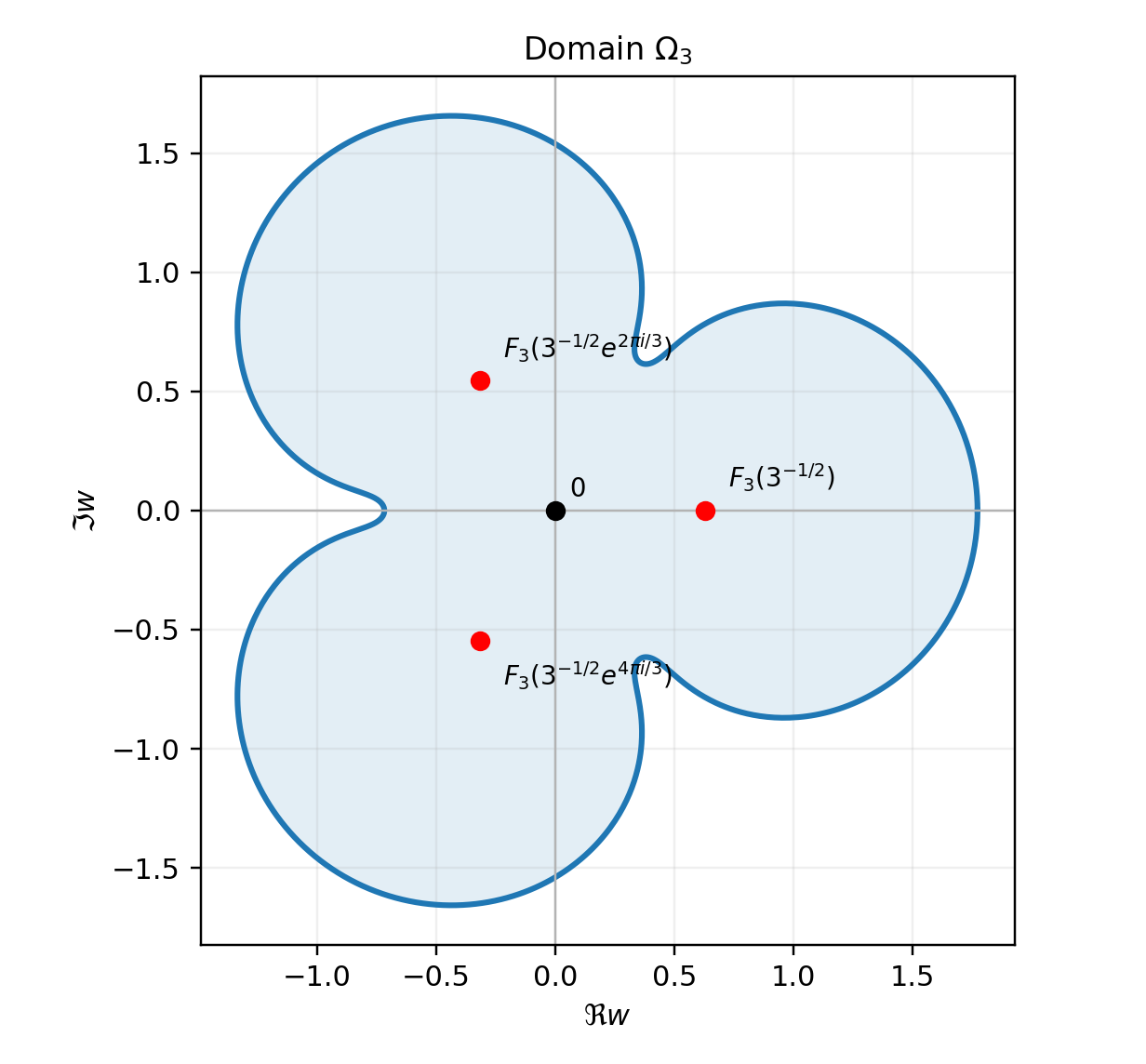}
\caption{The domain $\Omega_3$, \eqref{eq:centered-estimate} is satisfied sometime with equality far away from the origin,
however the unique minimum is at the origin, with three degenerate critical points.}
\label{fig:plot3}
\end{minipage}
\end{figure}

$\,$\\
Let us set,
\begin{equation}\label{eq:F3}
{
F_3(z)=\int_0^z e^{\sqrt3\,\zeta^3}\,d\zeta,
\qquad\Omega_3=F_3(\D).}
\end{equation}
Actually it can be shown that $\Omega_3$ is bounded and and has a regular analytic Jordan boundary. Elementary arguments
show that \eqref{eq:centered-estimate} is satisfied and the equality holds if either $z=0$ or $|z|=\frac{1}{\sqrt{3}}$ and $e^{3i\theta}=1$. Also,
the critical points of $R$ are $p=0$ and $p_k=F_3\left(\frac{1}{\sqrt{3}}e^{2\pi k i/3}\right)$, $k=1,2,3$.
The critical points far away from the origin are degenerate while $p=0$ is non degenerate. Therefore the Robin function of
domains in $\mathfrak{R}*$ need not have a unique critical point, unless the inequality in  \eqref{eq:centered-estimate} is strict.
A Plot of $\om_3$ is drawn in Fig. \ref{fig:plot3}, see  \S \ref{app:plotR*}.\\

Another interesting example is the following,
\begin{equation}\label{eq:F4}
{
A=\frac{31}{16},\qquad
F_4(z)=\int_0^z e^{A\zeta^4}\,d\zeta,
\qquad \Omega_4=F_4(\D).}
\end{equation}

It can be shown that \eqref{eq:centered-estimate} is satisfied with the strict inequality far away from the origin, but
$\Omega_4$ is not star-shaped. Remark that since $F_4$ is univalent in a neighborhood of $\D$, the domain is smooth and consequently, by Proposition
\ref{pro:5.1} below, it cannot satisfy \eqref{eq:classR}, whence $\om\notin \mathfrak{R}$. A Plot of $\om_4$ is drawn in Fig. \ref{fig:plot4},
see \S \ref{app:plotR*}.\\

At last, let
\begin{equation}
{v(z)=1+\frac12z^2+\frac{15}{16}z^4}
\end{equation}
and
\begin{equation}
{
f(z)=z\exp\left[
\int_0^z
\frac{1/v(\zeta)-1}{\zeta}\,d\zeta
\right].}
\end{equation}
It turns out that $\Omega_2=f(\D)$ is bounded with analytic boundary, star-shaped and $f$ satisfies \eqref{eq:centered-estimate}
far away from the origin, but it does not satisfy \eqref{eq:classR}, whence $\om\notin \mathfrak{R}$. A Plot of $\om_2$ is drawn in Fig. \ref{fig:plot4},
see \S \ref{app:plotR*}.

\bigskip
\bigskip

\section{\bf Some properties of the Robin class. Non convex domains.}\label{app:2}
We first prove some general properties of the Robin class and then provide some examples.
Remark that if we do not assume some minimal regularity about $\om$, it is not true that \eqref{eq:classR} implies that $\om$ is simply connected.
For example if $\om=\D\setminus\{\frac12\}$, since a point has vanishing $H^1$ capacity, then, by well known arguments
(see for example Section 2.1, pp. 523-524 in \cite{BBS}), the Green function, defined as in the Appendix \S \ref{app:1} below,
is the same as that on $\D$. Therefore the Robin function $R$ is as well the same as that on $\D$,
and consequently \eqref{eq:classR} is satisfied with $p=0$, although obviously $\om$ is not simply connected.
Remark also that in this case there is no Green function at hand defined as in \eqref{eq:Green}, since there is no conformal bijection from $\om$ to $\D$.\\
These considerations motivate the following proposition, where we recall that if $\om\in \mathfrak{R}$ then it is simply connected by assumption. In the statement
hereafter $\nu(z)$, $z\in\pa \om$ denotes the unit outer normal.  Actually the first part of the proof is concerned with starshapedness of domains in
$\mathfrak{R}$, about which Lemma \ref{lem:starshape} provides a quantitative estimate. This why the proof of Lemma \ref{lem:starshape} is included in the
the body of the proof below.
\begin{proposition}\label{pro:5.1}$\,$\\
Assume $\om\in \mathfrak{R}$ and let $p$ be defined in \eqref{eq:classR}. Then $\om$ is star-shaped with respect to $p$ and $\nabla R_c(p)=0,D^2R_c(p)\geq0$.\\
Assume $\om$ is open and bounded and satisfies \eqref{eq:classR}. Then: \\
(a) if $\om$ is regular for the Dirichlet problem in the sense of Wiener {\rm (\cite{GT})}, then it is star-shaped with respect to $p$.
In particular $\om\in \mathfrak{R}$;\\
(b) if $\om$ is of class $C^1$, then it is star-shaped with respect to $p$ and $(x-p)\cdot \nu(x)\geq 0$, $x\in \pa \om$;\\
(c) if $\om$ is of class $C^2$, then it is star-shaped with respect to $p$ and $(x-p)\cdot \nu(x)> 0$, $x\in \pa \om$.
\end{proposition}
\proof$\,$ We first prove that a simply connected domain $\om$ that satisfies \eqref{eq:classR} is star-shaped with respect to $p$.
We shortly illustrate the point and then prove Lemma \ref{lem:starshape}.\\
Let $f:\D\to \om$ be the Riemann map with $f(0)=p$, where $p$ is as in \eqref{eq:classR} and consider the subdomain $\D(r):=f(\{|w|<r\})$.
For $r<1$ fixed let $w=re^{i\theta}$, $z=f(w)$, then the tangent vector on $\pa \D(r)$ is $iwf'(w)$ and consequently the
exterior unit normal takes the form, $\nu_r(z)=\frac{wf'(w)}{r|f'(w)|}$. Thus,

\begin{align}\label{hp:bdy}
(z-p)\cdot\nu_r(z)
&=
\re \left[
(f(w)-p)\frac{\overline{wf'(w)}}{r|f'(w)|}
\right]\\
&=
r|f'(w)|
\re \left(\frac{f(w)-p}{wf'(w)}\right)=r|f'(w)|
\re \Psi(w),\nonumber
\end{align}

where $\Psi(w)=\frac{\psi(w)}{w}=\frac{f(w)-p}{wf'(w)}$ is the function used in the statement of Lemma \ref{lem:starshape}. Therefore,
$\re \Psi(w)>0$ implies that the angle $\alpha$ between the vector $z-p$ and $\nu_r(z)$ is acute, as it satisfies $\re \Psi(w)=\frac{|f(w)-p|}{|wf'(w)|}\cos(\alpha)$.
Clearly, if $\re \Psi(re^{i\theta})>0$ for any $\theta$, then $\D(r)=f(\{|w|<r\})$ is strictly starshaped with respect to $p$. Indeed we have,
\begin{equation*}
\begin{aligned}
\frac{d}{d\theta}\arg\left(f(re^{i\theta})-p\right)
=\re\frac{wf'(w)}{f(w)-P}=\re \frac1{\Psi(w)}=
{\frac{\re \Psi(r,\theta)}{|\Psi(w)|^2}}.
\end{aligned}
\end{equation*}
Thus, if $\re \Psi(re^{i\theta})>0$ for any $\theta$, the angle of $f(re^{i\theta})-p$ all along $\partial\D(r)$ is strictly increasing
and its total variation is $2\pi$, because $f(w)-p$ has only one simple zero at $w=0$. Therefore, every straight half line from $p$ meets
$\partial\D(r)$ just once. Since $\Omega=\bigcup_{0<r<1}\D(r)$, $\re \Psi(w)>0$ in $\D$ implies that $\Omega$ is starshaped
with respect to $p$.\\

Next we present the proof of Lemma \ref{lem:starshape}.\\
\emph{The proof of Lemma \ref{lem:starshape}.}\\
We use a Riemann map $f:\D\to \om$ with $f(0)=p$ and define
$$
\psi(w)=\frac{f(w)-p}{f'(w)},
$$
which satisfies $\psi'=1-\psi f''/f'$. Thus, in view of \eqref{eq:RobD}, we see that \eqref{eq:classR} takes the form,
\begin{align}
(x-p)\cdot \nabla R_c(x)
 &=\frac1{2\pi}\re\left[
     \psi(w)\left(\frac{2\overline w}{1-|w|^2}
                         -\frac{f''(w)}{f'(w)}\right)\right]
 \notag\\
 &=\frac1{2\pi}\left[
       \re \psi'(w)-1+
       \frac{2\re(\overline w \psi(w))}{1-|w|^2}\right]\geq 0.
 \label{eq:qg}
\end{align}

Write $\Psi(w)=\frac{\psi(w)}{w}$,  $w=re^{i\theta}$ and $U(r,\theta)=\re \Psi(re^{i\theta})$, thus, in view of $\psi'(w)=\Psi(w)+w\Psi'(w)$, we have
\[
\partial_rU(r,\theta)=\re (e^{i\theta}\Psi'(re^{i\theta})),
\qquad
\re (w\Psi'(w))=r\partial_rU(r,\theta).
\]
Therefore, \eqref{eq:qg} becomes
\begin{equation}\label{eq:q-radial}
2\pi (x-p)\cdot \nabla R_c(x)
=r\partial_rU+\frac{1+r^2}{1-r^2}U-1\geq 0,
\end{equation}
or equivalently,
\[
\frac{\partial}{\partial r}
\left(\frac{rU(r,\theta)}{1-r^2}\right)
=\frac{r(1-r^2)\partial_rU+(1+r^2)U}{(1-r^2)^2}
\geq\frac1{1-r^2}.
\]
Since $U(r,\theta)\to1$ as $r\downarrow0$, integration from $0$ to $r$ gives \eqref{eq:positive-real-part}, that is
\begin{equation*}
{
\re \Psi(re^{i\theta})
\geq\frac{1-r^2}{r}\tfrac12\log[(1+r)/(1-r)]>0,
\qquad 0<r<1,
}
\end{equation*}
which, together with $\Psi(0)=1$, proves $\re \Psi>0$ throughout $\D$.
\finedim
\smallskip

Next we prove that
\begin{equation*}
 \nabla R_c(p)=0,
 \qquad D^2R_c(p)\geq0,
\end{equation*}
where $D^2R_c$ is the Hessian of $R_c$. Indeed, fixing a unit vector $\nu\in\R^2$,
for all sufficiently small $t$ of either sign, Taylor expansion gives
\begin{equation*}
\left.(x-p)\cdot \nabla R_c(x)\right|_{x=p+t\nu} = t\,\nu\cdot\nabla R_c(p) +t^2 \nu\cdot D^2R_c(p)\nu+o(t^2).
\end{equation*}
If $\nu\cdot\nabla R_c(p)\ne0$, choosing the opposite sign of $t$
makes the first term negative and dominant as $t\to0$. This contradicts \eqref{eq:classR}.
Hence $\nu\cdot\nabla R_c(p)=0$ for every unit vector $\nu$, so $\nabla R_c(p)=0$.
With the linear term removed, divide by $t^2>0$ and
let $t\to0$. The result is
\[
\nu\cdot D^2R_c(p)\nu\geq0
 \qquad\text{for every unit vector }\nu,
\]
which proves that the Hessian is positive semidefinite.\\

At this point we drop the assumption $\om\in \mathfrak{R}$ and suppose that $\om$ is open, bounded and satisfies \eqref{eq:classR}. It is understood that
in the rest of this proof the Robin function is obtained via the Green function defined on a general domain as in section \S \ref{app:1}.\\
\emph{Proof of (a).}\\
Assume that $\om$ is regular for the Dirichlet problem in the sense of Wiener (\cite{GT}).
In this situation, we prove that $\om$ is star-shaped with respect to $p$.
By contradiction assume that $\om$ is not star-shaped with respect to $p$. Suppose first that there exists an half line of the form
$p(t)=p+t\nu$, $|\nu|=1$, $t\in\R$ such that $p(t)$ is not in $\om$ for some positive $t$ but is back in $\om$ for some larger $t$.
Since $\om$ is open there exists
$0<t_1<t_2$ such that $p(t_1)\in \pa \om$ and $p(t)\in \om$ for $t\in(t_1,t_2)$. Let $R_p(t)=R_c(p(t))$, from \eqref{eq:classR} we have
$$
R'_p(t)=\nu\cdot\nabla R_c(p(t))=\frac1t (p(t)-p)\cdot\nabla R_c(p(t))\geq 0, \quad t\in(t_1,t_2).
$$
Therefore, for any $t_1<t<s<t_2$ we would have $R_p(t)\leq R_p(s)$ and then $\lim\limits_{t\to t_1^+}R_p(t)$ would be bounded which is
impossible since it is well known (see Proposition 2.1 in \cite{BHV}) that if $\om$ is regular for the Dirichlet problem in the sense of Wiener,
then $R(t)\to +\ii$ as $t\to \pa \om$. The case where $(t_1,t_2)$ is replaced by a point is worked out by the same argument.\\

\emph{Proof of (b).} By \emph{(a)} we have that $\om$ is star-shaped. Fix $x\in\partial\Omega$,
by approximation with interior points and star-shapedness,
\[
x-s(x-p)\in\overline\Omega,\qquad 0\leq s\leq1.
\]
Let $\phi$ be a $C^1$ local defining function near $x$, i.e. for $r$ small enough, $B_r(x)\cap \pa \Omega$ coincides with $\{\phi=0\}$ and
$B_r(x)\cap \Omega$ with $\{\phi<0\}$. Thus $\nabla\phi(x)$ is directed as the outer unit normal and for small $s>0$,
\[
\phi(x-s(x-p))\leq 0=\phi(x).
\]
Taking the right derivative at $s=0$ gives $-(x-p)\cdot\nabla\phi(x)\leq0$, hence $(x-p)\cdot\nu(x)\geq0$.\\

\emph{Proof of (c).} In view of \emph{(a)} we have $\om \in \mathfrak{R}$ and we keep the same notations as in the first part of the proof,
with $f:\D\to \om$ the Riemann map with $f(0)=p$, $p$ as in \eqref{eq:classR} and consider the subdomain $\D(r):=f(\{|w|<r\})$.
By classical regularity theory of conformal maps (\cite{pom}) for domains of class $C^{1,\eta}$, $0<\eta<1$, we have a $C^{1,\eta}$
extension of $f$ with $f'$ nonzero on $\overline\D$. Therefore $\Psi(w)=\frac{\psi(w)}{w}=\frac{f(w)-p}{wf'(w)}$ is continuous on $\overline\D$.
Putting $U(r,\theta)=\re \Psi(re^{i\theta})$ from \eqref{eq:q-radial} we deduce once more
\[
\frac{\partial}{\partial r}
\left(\frac{rU(r,\theta)}{1-r^2}\right)
=\frac{r(1-r^2)\partial_rU+(1+r^2)U}{(1-r^2)^2}
\geq\frac1{1-r^2}.
\]

Since $U(0,\theta)=1$, integration yields
\begin{equation}\label{eq:lowerU}
U(r,\theta)\geq\frac{1-r^2}{r}\tfrac12\log[(1+r)/(1-r)]
=(1+o(1))(1-r)\log\frac1{1-r}, \; \mbox{ as } r\nearrow1.
\end{equation}
Let $h_p(z)=(z-p)\cdot \nu(z)$, from \emph{(b)} we have $h_p\geq 0$ on $\pa \om$. Suppose by contradiction that $h_p(f(e^{i\theta_0}))=0$.
On a $C^2$ boundary, $h_p$ is $C^1$ in the arclength parametrization.
It is nonnegative and vanishes at this point, so its tangential derivative is zero. Recall from \eqref{hp:bdy} that
\[
\begin{aligned}
(z-p)\cdot\nu_r(z)
&=
\re \left[
(f(w)-p)\frac{\overline{wf'(w)}}{r|f'(w)|}
\right]\\
&=
r|f'(w)|
\re \left(\frac{f(w)-p}{wf'(w)}\right)=r|f'(w)|
\re \Psi(w).
\end{aligned}
\]
Consequently, for $r=1$, we have $|\zeta|=1$,
$\overline{\zeta f'(\zeta)}/|f'(\zeta)|
=|f'(\zeta)|/(\zeta f'(\zeta))$ and consequently
\begin{align}
h_p(f(\zeta))
&=\re \left((f(\zeta)-p)
        \frac{\overline{\zeta f'(\zeta)}}{|f'(\zeta)|}\right)\notag\\
&=|f'(\zeta)|\re \left(\frac{f(\zeta)-p}{\zeta f'(\zeta)}\right)
 =|f'(\zeta)|\re \Psi(\zeta).
\label{eq:normal}
\end{align}
Since the boundary parametrization by $f$ is regular $C^1$, \eqref{eq:normal} obviously implies that,
\begin{equation}\label{eq:eo}
U(1,\theta_0+t)=\frac{h_p(f(e^{i\theta}))}{|f'(e^{i\theta})|}=o(|t|),\qquad t\to0.
\end{equation}

The harmonic function $U=\re \Psi$ is continuous on $\overline{\D}$ and we claim that
\eqref{eq:eo} implies
\begin{equation}\label{eq:oP}
U(r,\theta_0)=o\left((1-r)\log\frac1{1-r}\right), \; \mbox{ as } r\nearrow1,
\end{equation}
which contradicts \eqref{eq:lowerU}. Thus we are left to prove \eqref{eq:oP} and we use the Poisson formula
\[
U(r,\theta_0)=\frac{1}{2\pi}\int_{-\pi}^{\pi}\frac{1-r^2}{|e^{it}-r|^2}\,U(1,\theta_0+t)\,dt.
\]
Let $\delta=1-r$, then for $r\geq1/2$ and $|t|\leq\pi$,
\[
\frac{1-r^2}{|e^{it}-r|^2}\leq C\frac{\delta}{\delta^2+t^2}.
\]
Given $\epsilon>0$, choose $\sigma>0$ so that
$0\leq U(1,\theta_0+t)\leq\epsilon|t|$ for $|t|<\sigma$. The integral over this arc is bounded by
\[
C\epsilon\delta\int_0^\sigma\frac{t}{\delta^2+t^2}\dd t
\leq C\epsilon\delta\log(1/\delta)+O_\sigma(\epsilon\delta).
\]
The rest of the circle contributes $O_\sigma(\delta)$. Dividing by $\delta\log(1/\delta)$ and letting first $\delta\searrow0$ and then
$\epsilon\searrow0$, we obtain \eqref{eq:oP}.
\finedim

\bigskip

\subsection{Examples of non convex domains in $\mathfrak{R}$}
\begin{figure}[htbp]
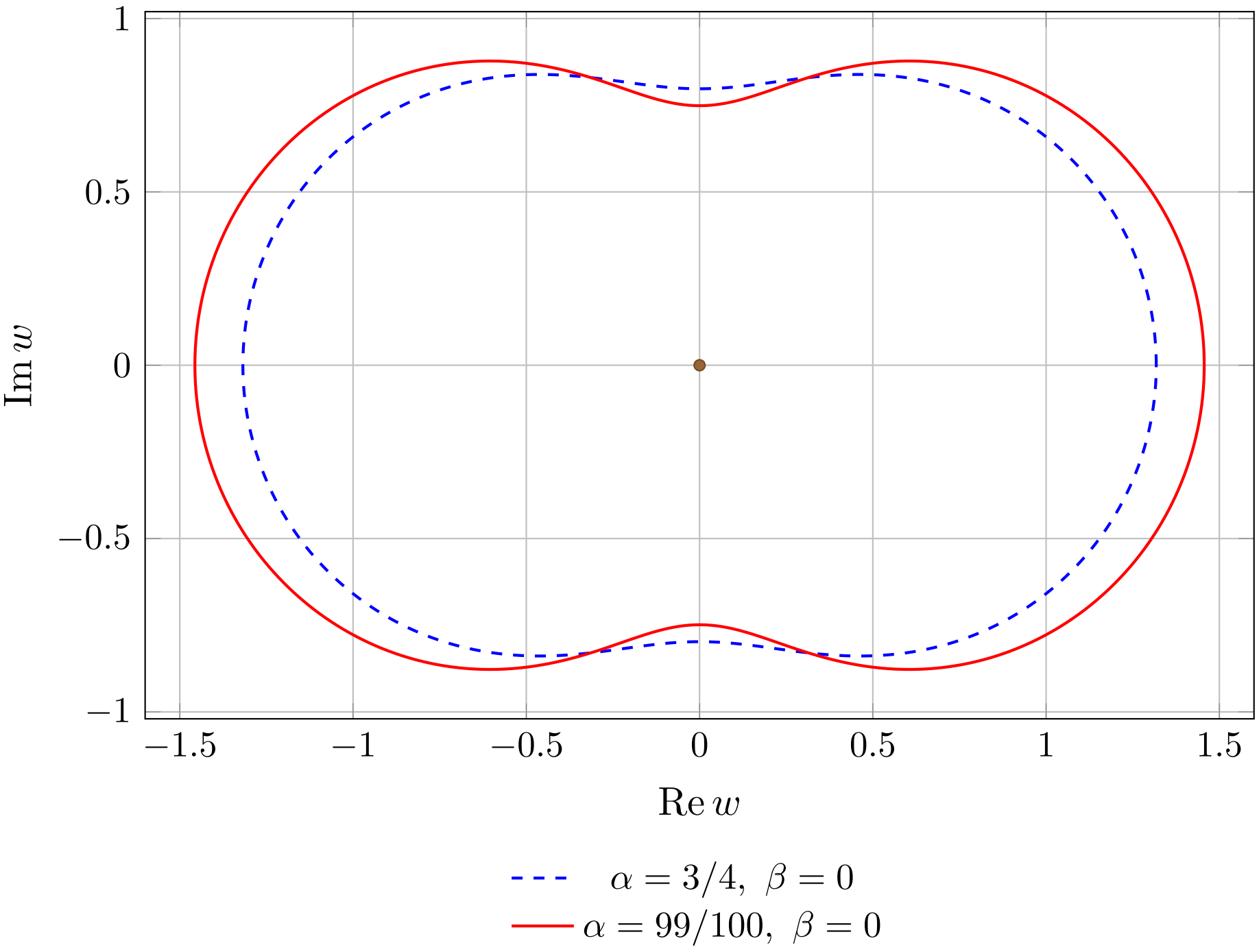
\centering

\caption{Plot of $\om$ for $\alpha=3/4$ versus $\alpha=99/100$, with $\beta=0$. The domains are not convex, nevertheless belong to $\mathfrak{R}$.}
\label{fig:plotab}
\end{figure}

$\,$\\
For the ease of the presentation in this section we use $z\in\D$, $f(z)\in\om$ and define
$$
q_0(x)=x\cdot \nabla R_c (x),\qquad x\in \om.
$$
Let
\begin{align*}
f_\al(z)=\int_0^{z}e^{\al\xi^2}d\xi,\qquad \frac12<\al<1,
\end{align*}
which maps $\D$ to a non convex domain, as in fact
\begin{align*}
\re \left.\left(1 + z\frac{f''_\al(z)}{f'_\al(z)}\right)\right|_{z= i r}=1-2\al r^2<0,
\end{align*}
as far as $1>r>1/\sqrt{2\al}$. We elaborate on this example to produce a family of non convex, star-shaped domains in $\mathfrak{R}$.\\
Let $0\leq\alpha<1$, $0\leq\beta\leq1/2$ and define,
\begin{equation}\label{eq:new-family}
 A(z)=\alpha z^2-\beta z^4,\qquad
 f_{\al,\beta}(z)=\int_0^z e^{A(\zeta)} d\zeta,\qquad
 \om=f_{\al,\beta}(\D).
\end{equation}
Classical arguments show that $f_{\al,\beta}$ is univalent on a neighborhood of $\overline\D$, and
$\om$ is a bounded simply connected domain with analytic Jordan boundary.
Moreover,
\begin{equation}\label{eq:hessian}
 D^2R(0)=\frac1\pi
    \begin{pmatrix}1-\alpha&0\\0&1+\alpha\end{pmatrix},
\end{equation}
\begin{equation}\label{eq:h-lower}
 x\cdot \nu(x) \geq e^{-2(\alpha+\beta)}\cos(\alpha+\beta)>0
 \qquad x\in\partial\om,
\end{equation}
and if $t=|z|^2\in(0,1)$ and $L=\alpha t+\beta t^2$, then
\begin{align}
 q_0(f_{\al,\beta}(z))
 &\geq\frac{t e^{-L}}{\pi(1-t)}
    \bigl[\cos L-(\alpha+2\beta t)(1-t)\bigr]\label{eq:q-main}\\
 &>\frac{t e^{-L}}\pi\bigl[(1-\alpha)+(1-2\beta)t\bigr]>0.
 \label{eq:q-simple}
\end{align}
We prove that $\om$ is non convex whenever $2\alpha+4\beta>1$.\\
Parametrize the positively oriented boundary by
$\gamma(\theta)=f_{\alpha,\beta}(e^{i\theta})$. Direct differentiation yields
\[
 \gamma'=izf'(z),\quad
 \gamma''=-zf'(z)-z^2f''(z),\quad
 \frac{\gamma''}{\gamma'}=i\left(1+z\frac{f''}{f'}\right),
 \qquad z=e^{i\theta}.
\]
Recall that if $\varphi(\theta)=\arg (\gamma'(\theta))$ is the angle of the tangent vector, then the curvature is defined by
$\kappa(\theta)=\frac{\varphi'(\theta)}{|\gamma'(\theta)|}$. Since $\varphi'(\theta)=\mbox{Im}\frac{\gamma''(\theta)}{\gamma'(\theta)}$, we have
\begin{equation}\label{eq:curvature}
{\quad
 \kappa_{\alpha,\beta}(\theta)
 =e^{-\alpha\cos2\theta+\beta\cos4\theta}
       \bigl(1+2\alpha\cos2\theta-4\beta\cos4\theta\bigr).
 \quad}
\end{equation}
Clearly we have
\begin{equation}\label{eq:neck-curvature}
 \kappa_{\alpha,\beta}(\pi/2)
 =\kappa_{\alpha,\beta}(3\pi/2)
 =e^{\alpha+\beta}(1-2\alpha-4\beta),
\end{equation}
which is negative as far as $2\alpha+4\beta>1$. It is well known that negative signed curvature is incompatible with a
convex domain, as it violates the property of a tangent line to be a supporting line. Plots of are $\om$
for $\alpha=\frac{3}{4},\frac{99}{100}$ and $\beta=0$ and $\alpha=\frac{3}{4}$ and $\beta=\frac12$ are drawn in Figures \ref{fig:plotab}, \ref{fig:first}, see
\S \ref{app:plotR*}.

\subsection{Examples of star-shaped domains not in $\mathfrak{R}$ and not in $\mathfrak{R}*$}
\begin{figure}[t]
\centering
\includegraphics[width=.48\textwidth]{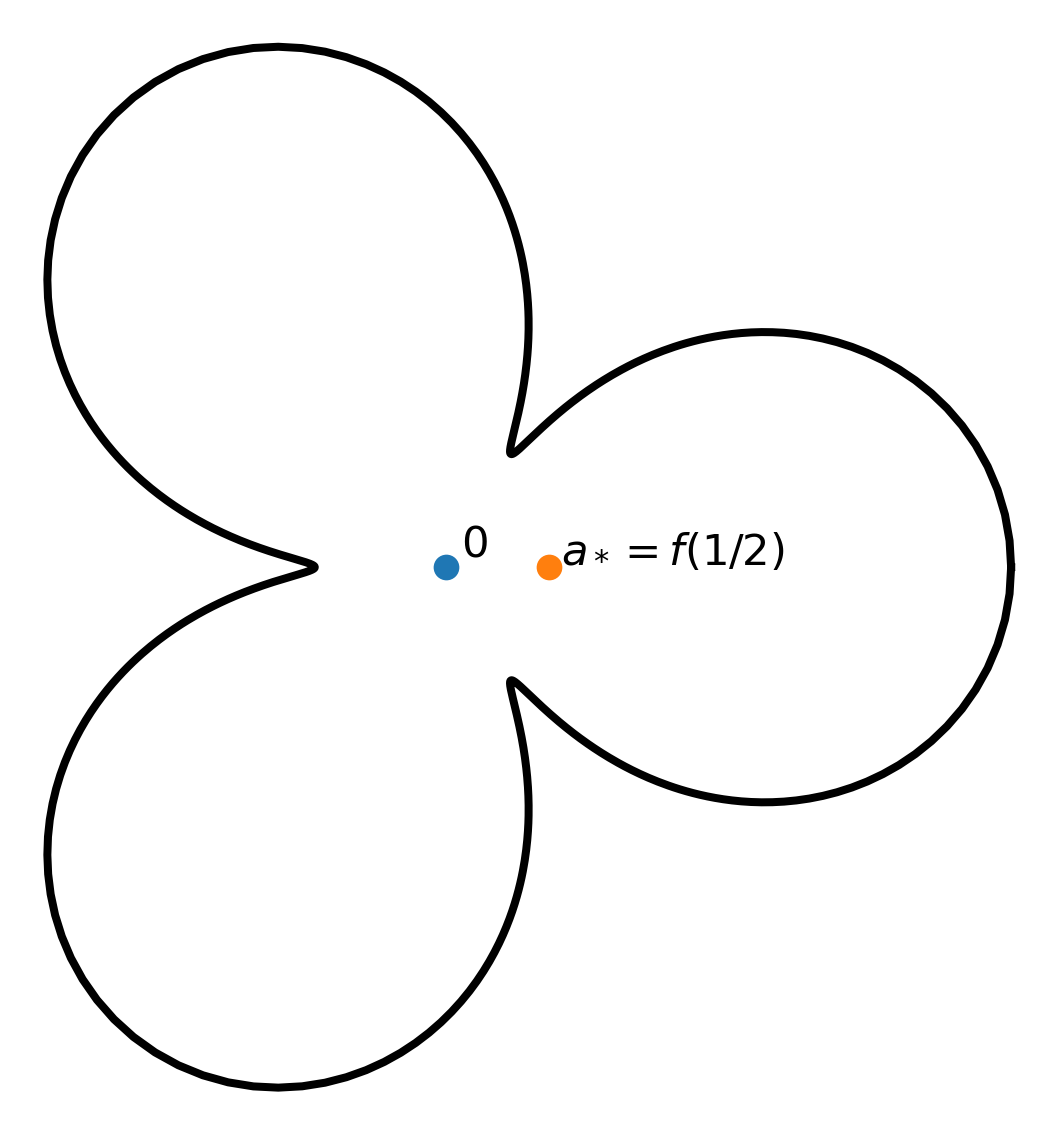}
\caption{The domain $\Omega=f(\D)$ for the map $f(z)=z(1-4z^3/5)^{-2/3}$. The origin is a strict center of star-shapedness and a
nondegenerate local minimum of the Robin function, while the marked point $a_*=f(1/2)$ satisfies $\left.x\cdot \nabla R_c(x)\right|_{x=a_*}<0$. In particular
$\Omega\notin \mathfrak{R}$.}
\label{fig:last}
\end{figure}

$\,$\\
Let $c=4/5$ and define
\begin{equation*}
f(z)=z(1-cz^3)^{-2/3},\qquad \Omega=f(\D),
\end{equation*}
using the holomorphic branch equal to $1$ at $z=0$ for the factor
$(1-cz^3)^{-2/3}$. Then it can be shown by classical arguments that
$\Omega$ is bounded and simply connected, and its boundary is a
regular real-analytic Jordan curve. Moreover $\Omega$ is star-shaped about $0$, with
$x\cdot\nu(x)>0$ for $x\in\partial\Omega$, $\nabla R_c(0)=0$ and $D^2R_c(0)=\pi^{-1}I$.
Nevertheless at the interior point $a_*=f(1/2)$
one has
\begin{equation*}
{\left.x\cdot \nabla R_c(x)\right|_{x=a_*}=-\frac8{121\pi}<0.}
\end{equation*}
In particular, there is no point $p\in\Omega$ such that $(x-p)\cdot \nabla R_c(x)\geq0$ throughout
$\Omega$ and $\Omega\notin\mathfrak{R}$. Moreover,
\[
 \left.z\frac{f''(z)}{f'(z)}\right|_{z=1/2}=
 \frac{2\cdot \frac1{10}\left(4+\frac1{10}\right)}{1-\frac1{100}}
 =\frac{82}{99},
\]
and,
\[
 \left.\frac{2|z|^2}{1-|z|^2}\right|_{z=1/2}=
 \frac{2\cdot\frac14}{1-\frac14}=\frac23=\frac{66}{99}.
\]
Therefore,
\[
\re \!\left(z\frac{f''(z)}{f'(z)}\right)>
\frac{2|z|^2}{1-|z|^2}
\qquad\text{at }z=\frac12,
\]
implying that \eqref{eq:centered-estimate} fails and $\om\notin\mathfrak{R}*$.\\
It can be shown that the Robin function of this domain has six critical points other than the origin.
The plot of the domain is shown in Fig. \ref{fig:last}, see \S \ref{app:plotR*}.

\bigskip
\bigskip

\section{APPENDIX}

\subsection{\bf The Green function.}\label{app:1}
Remark that disk automorphisms preserve $\left|\frac{u-v}{1-u\overline v}\right|$,
so \eqref{eq:Green} does not depend on the chosen Riemann map $f:=g^{-1}$. We prove the following,\\
{\bf Claim.} For any $y\in \om$, $G(z(x),\eta(y))$ coincides with the unique solution
$G_c(\cdot,y)\in L^1_{\rm loc}(\om)$ of
\begin{equation}\label{eq:distribution-G}
\graf{
 \int\limits_\Omega G_c(x,y)(-\Delta\varphi(x))d x
 &=\varphi(y)\qquad \forall \varphi\in C^\infty_c(\Omega), \\\,\\
 \lim\limits_{\om\ni x \to x_0}G_c(x,y)&=0,\qquad x_0\in\partial \om.
 }
\end{equation}
{\em Proof of Claim.} First of all, let $G(z,w)$ be defined as in \eqref{eq:Green} then, for fixed $w\in \om$, $G(z,w)=\frac1{2\pi}\log\frac{1}{|z-w|}-H(z,w)$, where $H(z,w)$ is harmonic, see \eqref{eq:H-formula}. Therefore $G(z,w)$ satisfies the equation in
\eqref{eq:distribution-G}. We prove that
$$
\lim\limits_{\om\ni z \to z_0}G(z,w)=0, \qquad z_0\in \pa \om.
$$
Let $g_w:\om \to \D$ be a conformal bijection such that $g_w(w)=0$, thus we have,
\begin{equation}\label{eq:affine}
G(z,w)=-\frac{1}{2\pi}\log|g_w(z)|, \quad z\neq w.
\end{equation}
Take any sequence $\om\ni z_n \to z_0$, we necessarily have $|g_w(z_n)|\to 1$. Indeed, otherwise we would have, possibly along a subsequence,
$|g_w(z_n)|\leq r<1$ and consequently, putting $f_w=g_w^{-1}$,
$$
\{z_n\}\subset f(\{|\eta|\leq r\}).
$$
Therefore, since $f(\{|\eta|\leq r\})$ is compact subset of $\om$, $z_n$ cannot converge to $\pa \om$, which is a contradiction. This fact proves
that $G(z,w)$ satisfies the boundary condition in \eqref{eq:distribution-G}.\\
We are left to prove that there is at most one solution of \eqref{eq:distribution-G}. However, this is a well known consequence of the Weyl Lemma, since
the difference of any two solutions, say $w$, would be in $L^1_{\rm loc}(\om)$ and harmonic in the sense of distributions. Thus, by the Weyl Lemma, it would be
in $C^{\ii}(\om)$ and harmonic. At this point, the boundary condition would imply that $w$ admits a continuous extension up to $\pa \om$, such that
$\lim\limits_{\om\ni x \to x_0}w(x)=0$. Thus, by the maximum principle, $w=0$ on $\ov{\om}$. \finedim

\bigskip
\bigskip

Remark that there is a variational way to prove existence of at least one solution of \eqref{eq:distribution-G}, we report it here for the sake of completeness.\\
The construction of $G_c$ does not require simple connectedness. Write
\[
 \Gamma_y(x)=-\frac1{2\pi}\log|x-y|,\quad x\neq y,
\]
choose $\chi_y\in C^\infty_c(\Omega)$ with $\chi_y=1$ near $y$, and let $\gamma_y=\chi_y\Gamma_y$. Then
\begin{equation}\label{eq:cutoff-source}
 -\Delta \gamma_y=\delta_y+f_y,\qquad
 f_y=-2\nabla\chi_y\cdot\nabla\Gamma_y-\Gamma_y\Delta\chi_y
       \in C^\infty_c(\Omega),
\end{equation}
where we use that all derivatives of $\chi_y$ vanish near $y$.
Since $\Omega$ is bounded, Poincar\'e's
inequality holds on $H^1_0(\Omega)$, for example by zero extension to
a containing ball. Lax--Milgram therefore gives a unique
$v_y\in H^1_0(\Omega)$ such that
\begin{equation}\label{eq:variational-v}
 \int_\Omega\nabla v_y\cdot\nabla\varphi d x
 =-\int_\Omega f_y\varphi d x
 \qquad \varphi\in H^1_0(\Omega).
\end{equation}
Standard elliptic estimates show that $v_y\in C^{\ii}(\om)$.  Define
\begin{equation}\label{eq:variational-G}
 G_c(x,y)=\gamma_y(x)+v_y(x),
\end{equation}
which clearly solves \underline{the equation} in \eqref{eq:distribution-G} and
the variational Dirichlet boundary condition,
\begin{equation}\label{eq:affine-condition}
 G_c(\cdot ,y)-\chi_y(\cdot)\Gamma_y(\cdot)\in H^1_0(\Omega).
\end{equation}

The construction is independent of $\chi_y$, since for two such
cutoffs their singular parts differ by a smooth compactly supported
function. The difference between the two candidates consequently
belongs to $H^1_0(\Omega)$ and is distributionally harmonic, whence it vanish by the Weyl Lemma.
The same argument proves uniqueness in the affine class \eqref{eq:affine-condition}, since the difference of any
two solutions is harmonic and belongs to $H^1_0(\Omega)$.
Moreover,
\[
 G_c(\cdot,y)\in W^{1,s}_0(\Omega)
 \qquad(1\leq s<2),
\]
because the cutoff logarithm belongs to these spaces and $v_y\in H^1_0(\Omega)$. At this point, by standard approximation arguments,
one can prove that the conformal Green function $G_\om(x,y)=G(z(x),w(y))$ satisfies $G_\om(x,y)-\gamma_y\in H^1_0(\Omega)$, implying by uniqueness
that $G_{\om}=G_c$.

%\clearpage
%\end{document}

\clearpage

\subsection{\bf Plots of domains concerning the Robin and Robin* classes.}\label{app:plotR*}

\begin{figure}[htbp]\centering
%

\caption{A pronounced non convex region:
$\alpha=3/4$ is fixed and $\beta$ changes from $0$ to $1/2$.
The dotted chord in the new domain has midpoint above the central
boundary point. The domains are not convex, nevertheless belong to $\mathfrak{R}$.}
\label{fig:first}
\end{figure}

\clearpage
\end{document}